\documentclass[11pt]{amsart}
\usepackage{amssymb, amsmath, amsthm}
\usepackage{graphicx}
\usepackage{enumitem}
\usepackage{xcolor}
\usepackage[final]{hyperref}
\usepackage[a4paper, centering]{geometry}
\newtheorem{theorem}{Theorem}%
\newtheorem{proposition}[theorem]{Proposition}
\newtheorem{lemma}[theorem]{Lemma}
\newtheorem{corollary}[theorem]{Corollary}
\theoremstyle{definition}
\newtheorem{definition}[theorem]{Definition}
\theoremstyle{remark}
\newtheorem{remark}[theorem]{Remark}
\numberwithin{equation}{section}
\def\R{\mathbb{R}}
\def\e{\varepsilon}
\def\haus{\mathcal{H}^{n-1}}
\newcommand{\res}{\mathop{\hbox{\vrule height 7pt width .5pt depth 0pt
\vrule height .5pt width 6pt depth 0pt}}\nolimits}
\def\tor{\mathcal{T}}
\def\cp{{\mathrm{cap}}}%
\def\F{\mathcal{F}}
\def\J{\mathcal{J}}
\def\pp{p}%
\newcommand{\cpp}{\mathrm{C}_{\pp}}
\newcommand{\fvm}{{\mu}}%
\newcommand{\hd}{{\alpha}}%
\newcommand{\cF}{{\zeta}}%
\newcommand{\lm}{{\lambda}}%
\newcommand{\Hs}{{\haus\res\sphere}}%
\newcommand{\Hm}{{\haus}}
\newcommand{\dHs}{{d\haus}}
\def\curv{G}
\def\E{\mathcal{E}}
\def\S{\mathbb{S}}
\def\sphere{\S^{n-1}}

\def\Xint#1{\mathchoice
{\XXint\displaystyle\textstyle{#1}}%
{\XXint\textstyle\scriptstyle{#1}}%
{\XXint\scriptstyle\scriptscriptstyle{#1}}%
{\XXint\scriptscriptstyle\scriptscriptstyle{#1}}%
\!\int}
\def\XXint#1#2#3{{\setbox0=\hbox{$#1{#2#3}{\int}$ }
\vcenter{\hbox{$#2#3$ }}\kern-.6\wd0}}
\def\dashint{\mkern5mu\Xint-}
\def\Sint{\dashint_{\sphere}}

\DeclareMathOperator{\diam}{diam}
\DeclareMathOperator{\interior}{int}
\DeclareMathOperator{\dist}{dist}

\begin{document}

\title[Flows and fates of variational worn stones]{Flows and fates of variational worn stones}

\author[G.~Crasta, I.~Fragal\`a]{Graziano Crasta, Ilaria Fragal\`a}

\address[Graziano Crasta]{Dipartimento di Matematica ``G.\ Castelnuovo'',
Sapienza University of Rome\\
P.le A.\ Moro 5 -- 00185 Roma (Italy)}
\email{graziano.crasta@uniroma1.it}

\address[Ilaria Fragal\`a]{
Dipartimento di Matematica, Politecnico di Milano\\
Piazza Leonardo da Vinci, 32 -- 20133 Milano (Italy)}
\email{ilaria.fragala@polimi.it}



\date{January 4, 2027}

\begin{abstract} We 
consider the 
variational counterparts of  the motion by Gauss curvature 
introduced in our previous paper \cite{CF24}, 
 in which  the surface area measure is replaced by the first variation  measure  of the torsional rigidity,
of the first Dirichlet eigenvalue, or of the Newtonian capacity.
 Restricting to origin-symmetric convex bodies,  we prove the existence of  global solutions of a time-discretized 
version of these flows, and we show that, up to subsequences,  they converge to ultimate shapes which solve the logarithmic Minkowski problem for the corresponding functional. For torsion and eigenvalue,  such solutions are unique  (up to dilations),  while this is not the case  for capacity: we prove that, for a suitable smooth weight, there exist stones with different initial shapes ending up in different ultimate shapes.  Related to this phenomenon, 
we also show that capacity {\it does not} satisfy the logarithmic Brunn--Minkowski inequality, in contrast with recent results for volume, torsion and eigenvalue \cite{LLS26, OAI26}.
 Finally, we prove strict convexity and $C^{1,\beta}$ regularity for the Minkowski problems for torsion and eigenvalue with densities bounded between two positive constants, and we deduce that, for a smooth weight, the ultimate shapes are smooth.
\end{abstract}

\maketitle

\section{Introduction}\label{sec:intro}

\subsection{The model of variational worn stones}
In Firey's model for worn stones \cite{firey},   a convex surface moves with normal speed equal to the Gauss curvature 
(the inverse of the density of the surface area measure).
In terms of the support function $h(\cdot, t)$ of the convex body representing the stone at time $t$,  the flow reads
\begin{equation}\label{f:firey} \frac {\partial h}{\partial t} (x, t)=-\cF\,\curv(x, t)+h(x, t) \,,\qquad(x,t)\in\sphere\times(0,+\infty)\,, 
\end{equation}
where  $\cF \in \R$ is a suitable normalization constant chosen so as to keep the volume fixed,
and 
$\curv(x, t)$ is the Gauss curvature  computed  at the boundary point which, at time $t$, has 
outer normal $x\in\sphere$.

In \cite{CF24} we introduced variational analogues of this model, in which the volume is replaced by a functional $\mathcal F$ which may be  
the torsional rigidity, the first Dirichlet eigenvalue of the Laplacian, or the Newtonian capacity (the latter for $n\ge3$). 
In the sequel we shall denote these energies respectively by  $\tor,\ \lambda_1,\ \cp$, and by 
$u$  the  associated ``ground state'', i.e., respectively, 
 the torsion function, the normalized eigenfunction, or the capacitary potential.  
The first variation  measure of $\F$, 
 which plays the same role as the surface area measure for volume, 
 is the measure $\fvm _{\F}:= |\nabla u|^2\,d\haus$  pushed forward to $\sphere$ by  the Gauss map. In particular, 
for bodies with smooth boundary and positive Gauss curvature its density on the unit sphere equals  $|\nabla u(\nabla h)|^2/\curv$, where $\nabla h$ is the gradient of the $1$-homogeneous extension of the support function $h$, so that $\nabla h(x)$ is the boundary point with outer normal $x$. 
 Thus, replacing the surface area measure by $\fvm_{\F}$,
 and allowing a smooth, even, positive weight $f$ on $\sphere$, the corresponding 
variational flow reads: 
\begin{equation}\label{f:flow}
\frac{\partial h}{\partial t}(x,t)=-\cF\,f(x)\,\frac{\curv(x,t)}{|\nabla u(\nabla h(x,t),t)|^2}+h(x,t)\,,
\qquad(x,t)\in\sphere\times(0,+\infty)\,,
\end{equation}
where now the value of the constant $\cF$ is chosen so as to preserve $\F$ along the flow, namely
\begin{equation}\label{f:zeta}
\cF:=\frac{|\hd|\,\F_0}{\int_{\sphere}f}\,,
\end{equation}
$\F_0$ being the energy of the initial body,  and 
$\hd$ the homogeneity degree of $\F$.  

 It turns out that, restricting to \emph{origin-symmetric} convex bodies  (a restriction which will be kept throughout the paper),
\eqref{f:flow} can be viewed as the gradient flow of  the entropy
\begin{equation}\label{f:entropy}
\E(\Omega):=\Sint f\log h_\Omega\,,
\end{equation}
with respect to a suitable metric on level sets of $\F$,  see Proposition~\ref{p:gradflow} for more details. 

As Firey did for the flow \eqref{f:firey},
in \cite{CF24}  we did not address the existence of a solution to the flow \eqref{f:flow}. 
Under the assumption  that a unique smooth solution exists, we proved that it converges up to subsequences 
 to an \emph{ultimate shape} solving, in the weak sense of~\eqref{f:weq} below, 
\begin{equation}\label{f:eq}
h\,\frac{|\nabla u(\nabla h)|^2}{\curv}=\cF\,f\qquad\text{on }\sphere\,.
\end{equation}
 In \cite{CF24} the weight $f$ was constant, but the argument applies to a general $f$ (as shown by the entropy dissipation computed in Subsection~\ref{ss:flow}). 
Equation~\eqref{f:eq} corresponds, in the special case of smooth bodies, to the more general \emph{logarithmic Minkowski problem} for $\F$,
which is formulated by analogy with the classical one \cite{BLYZ2} (see also \cite{BRF24}): a convex body  with the origin in its interior  is a solution of the logarithmic Minkowski problem if
its cone variational measure $h \mu _{\F}$ satisfies 
\begin{equation}\label{f:weq}
h \,\fvm  _{\F}=\cF\,f\,\Hs\qquad\text{as Borel measures on }\sphere\,.
\end{equation}

For  $f$ constant,  the rigidity results obtained in \mbox{\cite{CF24}}     show that the only  origin-symmetric  solutions to  \eqref{f:weq} are balls.
For  non-constant $f$, the uniqueness of the ultimate shapes 
 is,  similarly as for volume,  tied to logarithmic Brunn--Minkowski inequalities for the functionals $\F$,
which were proposed in \cite{CF24}. 

 In this paper we address three questions left open in \cite{CF24}: the existence of the flow~\eqref{f:flow}, which we address through a time discretization (Subsection~\ref{ss:intro-exist}), the uniqueness of the
ultimate shapes  (Subsection~\ref{ss:intro-uniq}), and their regularity (Subsection~\ref{ss:intro-reg}). 

\subsection{Existence of a time-discrete flow}\label{ss:intro-exist}

Gauss curvature flows are now well understood: the existence and convergence of  their  solutions  have been rigorously proved
\cite{A99, ACGL, AGN16, BCD, GuanNi, Tso}, and these flows have been applied to solve Minkowski-type problems \cite{BIS19, BIS21, CHZ19, CTWX22, chouwang00, LSW20}.

The situation is quite different for the variational flows~\eqref{f:flow}.
The main difficulty is that, besides the usual curvature estimates, the uniform parabolicity of~\eqref{f:flow} requires that $|\nabla u_t|$ stays bounded between two positive constants on $\partial\Omega_t$, where $\Omega_t$ is the convex body at time $t$ and $u_t$ is the associated ground state.
For the interior functionals $\tor$ and $\lambda_1$ the upper bound always holds (Proposition~\ref{p:F}(i)), while the lower bound may fail:
on a convex polytope, $\nabla u$ vanishes on the faces of dimension at most $n-2$, namely at the vertices if $n=2$, and at the vertices and along the edges if $n=3$.
For capacity the situation is reversed: $|\nabla u|$ is bounded from below on the boundary of any convex body (Lemma~\ref{l:hopf}), while on a polytope it blows up on the faces of dimension at most $n-2$.
In both cases, a two-sided bound for
$|\nabla u_t|$ on $\partial\Omega_t$ is actually a \emph{regularity} property, which excludes the formation of corners along the flow; in particular,
it cannot be deduced from $C^0$ information on $\Omega_t$, such as bounds of the form $B_r\subset\Omega_t\subset B_R$, which are satisfied also by polytopes. The existence of smooth flows for variational functionals is studied in \cite{CF17}.
 
We point out that 
 flows similar to \eqref{f:flow} have recently been used  in several papers to construct smooth solutions of Minkowski-type problems for torsional rigidity and similar
interior problems, see \cite{Hu24, HLM22, LZ24, SX22, ZZ24b, ZZ25, ZZ24, ZZ25b}.
However, the proofs of long-time existence given in these papers rely on a time-uniform positive lower bound for
$|\nabla u_t|$ on $\partial\Omega_t$, whose derivation, in our opinion, contains a gap, see Remark~\ref{r:lowerbound} for more details.

 In this paper we work with the implicit
time discretization of~\eqref{f:flow}. Its main advantage, which allows us to circumvent the difficulty described above, is that it does not
require any a priori regularity of the evolving bodies. Given a time step $\theta\in(0,1)$ and the body $K_j$, the next body is
defined by
\[
K_{j+1}:=\operatorname{argmax}\Big\{\int_{\sphere}f\log\big(h_{K_j}-(1-\theta)h_L\big)\,\dHs\ :\ \J(L)\ge\J(K_0),\ (1-\theta)L\subset K_j\Big\},
\]
 where $\J:=\F^{1/\hd}$ is the $1$-homogeneous normalization of $\F$, which is increasing with respect to inclusion; namely,
the condition $\J(L)\ge\J(K_0)$ reads $\tor(L)\ge\tor(K_0)$, $\lambda_1(L)\le\lambda_1(K_0)$, $\cp(L)\ge\cp(K_0)$, see Definitions~\ref{d:scheme} and~\ref{d:schemecap}
(for capacity, $L$ ranges over compact convex sets, possibly with empty interior).
We refer to Remarks~\ref{r:euler} and~\ref{r:minmov} for the interpretation of each step as an implicit Euler  scheme for~\eqref{f:flow},
when the obstacle $(1-\theta)L\subset K_j$ is not touched, and as a minimizing movement for the entropy \eqref{f:entropy}. 

 Our first result reads as follows.

\begin{theorem}\label{t:A}
Let $\F\in\{\tor,\lambda_1\}$ and $n\ge2$, or $\F=\cp$ and $n\ge3$.
Let $f\in C(\sphere)$ be even and strictly positive, let $K_0$ be an origin-symmetric convex body, and let $\theta\in(0,1)$.
Then the discrete flow $(K_j)_{j\ge0}$ with time step $\theta$ is well defined for every $j$, and:
\begin{itemize}
\item[(i)] every $K_j$ is an origin-symmetric convex body with $\F(K_j)=\F(K_0)$;

\item[(ii)] $j\mapsto\E(K_j)$ is non-increasing, with an explicit dissipation, see~\eqref{f:discent};

\item[(iii)] there are $0<\delta<D$, independent of $j$, with $B_\delta(0)\subset K_j\subset B_D(0)$;

\item[(iv)] every limit point of $(K_j)$ is  a solution of~\eqref{f:weq} with $\F=\F(K_0)$;

\item[(v)] $K_j=K_0$ for every $j$ if and only if $K_0$ is a solution of~\eqref{f:weq} with $\F=\F(K_0)$.
\end{itemize}
\end{theorem}

 The proof of Theorem~\ref{t:A} relies on the decrease of the entropy at each step, with an explicit dissipation (Lemma~\ref{l:discent}).
For torsion and eigenvalue, the resulting bound on the entropy, combined with the constraint on $\J$, gives statement (iii).
For capacity this is no longer the case: since $(n-1)$-dimensional sets have positive capacity, the constraint $\cp=\cp(K_0)$ does not
prevent the bodies from collapsing onto a hyperplane. We exclude this possibility by means of a one-sided Euler--Lagrange inequality
(Lemma~\ref{l:ELineq} and Proposition~\ref{p:width}), which quantifies the following mechanism: a body of width $2\e$ carries a cone variational measure of order $\e$
in a cap of area of order $\e^{n-1}$ around its thin direction, so that a step of the discrete flow cannot make a body thinner than a fixed threshold.
Once (iii) is established, the dissipation forces the limit points of the discrete flow to be solutions of~\eqref{f:weq}.
Conversely, every solution of~\eqref{f:weq} is a fixed point of the discrete flow, by the concavity of the functional maximized at each step
and the Brunn--Minkowski inequality for $\F$ (Lemma~\ref{l:stationary}).

 Thus, the set of ultimate shapes of our discrete flow, namely its limit points for initial bodies $K_0$ with $\F(K_0)=\F_0$, does not depend on $\theta$,
and consists exactly of the origin-symmetric solutions of the variational logarithmic Minkowski problem \eqref{f:weq} with $\F=\F_0$. 
 
We remark that Theorem~\ref{t:A}(iv) yields in particular the existence of origin-symmetric solutions of the capacitary logarithmic Minkowski problem for every even, positive
and continuous datum. To the best of our knowledge,  this result is not covered by the literature: \cite{KL21, XX22} deal only with discrete measures, \cite{Ji20} deals with the $\pp$-capacity for $1<\pp<2$, and the variational approach of \cite{LU24} does not cover capacity. 

\subsection{Uniqueness and non-uniqueness of the ultimate shapes}\label{ss:intro-uniq}

 Since the ultimate shapes are the origin-symmetric solutions of~\eqref{f:weq}, their uniqueness amounts to the uniqueness of
origin-symmetric solutions of the logarithmic Minkowski problem with prescribed energy. As for volume, this is tied to a logarithmic
Brunn--Minkowski inequality.

For volume, the picture is the following. For origin-symmetric convex bodies $K,L$ and $\lm\in(0,1)$, let $(1-\lm)\cdot K+_0\lm\cdot L:=B[h_K^{1-\lm}h_L^\lm]$
be their logarithmic combination, where $B[\cdot]$ is the Wulff shape (Section~\ref{sec:prel}). B\"or\"oczky, Lutwak, Yang and Zhang conjectured
the logarithmic Brunn--Minkowski inequality $|(1-\lm)\cdot K+_0\lm\cdot L|\ge|K|^{1-\lm}|L|^\lm$, proved it in the plane, and showed that, except in the equality cases, it implies
uniqueness in the even logarithmic Minkowski problem \cite{BLYZ} (for instance, boxes with parallel faces and equal volume have the same cone volume measure), which they solved in \cite{BLYZ2} (see also \cite{BG23, chenlizhu}
and the book \cite{BRF24}). After many partial results, among which \cite{KolMil, Sar, Sar2}, a proof of the conjecture has recently been announced
in \cite{OAI26}.

 For each of the variational functionals $\F$, in \cite{CF24} we proposed the  counterpart of this conjecture, namely the  inequality
\begin{equation}\label{f:logBM}
\J\big((1-\lm)\cdot K+_0\lm\cdot L\big)\ge\J(K)^{1-\lm}\J(L)^\lm\,,
\end{equation}
 where $\J=\F^{1/\hd}$ is the $1$-homogeneous normalization of $\F$ (see Subsection~\ref{ss:intro-exist}); as for volume, once its equality cases are characterized, it leads to uniqueness for~\eqref{f:weq}.
For torsion and eigenvalue, origin-symmetric solutions of~\eqref{f:weq} were obtained by Langharst and Ulivelli \cite{LU24} under a subspace
concentration condition (see also \cite{Hu23} for torsion without symmetry assumptions), and Liu, Lu and Sun \cite{LLS26}, building on \cite{OAI26},
have recently proved~\eqref{f:logBM}, with equality only for dilates, thus obtaining uniqueness up to dilations.
Combined with Theorem~\ref{t:A}, this gives the following result.

\begin{theorem}\label{t:E}
Let $\F\in\{\tor,\lambda_1\}$, $n\ge2$, and let $f\in C(\sphere)$ be even and strictly positive. For every $\F_0>0$,
equation~\eqref{f:weq} has exactly one origin-symmetric solution with $\F=\F_0$, and for every origin-symmetric convex body $K_0$
with $\F(K_0)=\F_0$ and every $\theta\in(0,1)$ the whole discrete flow of Theorem~\ref{t:A} converges to it.
\end{theorem}

 For capacity the picture changes completely, because flat bodies are not negligible:  the capacity of an $(n-1)$-dimensional bounded convex  set is  positive  and finite, whereas its volume and torsional rigidity vanish and its first Dirichlet eigenvalue is infinite.
 As a consequence, the logarithmic Brunn--Minkowski inequality fails for capacity:
\begin{theorem}\label{t:D}
Let $n\ge3$. There exist origin-symmetric convex bodies $K,L\subset\R^n$ such that
\[
\cp\big(\tfrac12\cdot K+_0\tfrac12\cdot L\big)<\cp(K)^{1/2}\,\cp(L)^{1/2}\,.
\]
\end{theorem}

 Theorem~\ref{t:D} marks a sharp difference from  Borell's Brunn--Minkowski inequality for capacity \cite{bor2}:
\[
\cp\big((1-\lm)K+\lm L\big)^{\frac1{n-2}}\ge(1-\lm)\,\cp(K)^{\frac1{n-2}}+\lm\,\cp(L)^{\frac1{n-2}}\,.
\]
 The intuitive reason for this difference is that,  when $K$ becomes flat and $L$ has non-empty interior, its logarithmic combinations with $L$ become flat as well, while its
Minkowski combinations $(1-\lm)K+\lm L$ contain $\lm L$, and keep a non-empty interior. Indeed, in Theorem~\ref{t:D} one can take $L$ the
unit ball and $K$ a thin slab of it (Proposition~\ref{p:nologBM}): as $K$ becomes thinner, both $K$ and $\frac12\cdot K+_0\frac12\cdot L$
shrink to the equatorial disc, which has positive capacity, smaller than that of the ball. 

By Theorem~\ref{t:D}, the approach of \cite{LLS26}, which derives uniqueness of solutions to the logarithmic Minkowski problem from the logarithmic  Brunn--Minkowski inequality~\eqref{f:logBM}, cannot be extended to capacity.
However, since~\eqref{f:logBM} is only a sufficient condition  for uniqueness, its failure does not exclude uniqueness by itself. Our next result shows that uniqueness does fail: for  a suitable weight $f$, the fate of a capacitary worn stone depends on its initial shape.

\begin{theorem}\label{t:nonuniq}
Let $\F=\cp$ and $n\ge3$. There exists an even, strictly positive $f\in C^\infty(\sphere)$, invariant under permutations of the
coordinates and reflections $x_i\mapsto-x_i$, such that for every $\gamma_0>0$:
\begin{itemize}
\item[(i)] equation~\eqref{f:weq} has at least $n+1$ distinct
origin-symmetric solutions with $\cp=\gamma_0$, which do not all have the same entropy~\eqref{f:entropy}; in particular, the cone capacitary measure $h_K\,\mu_K$ does not determine an
origin-symmetric convex body;
\item[(ii)] there exist an origin-symmetric cube $C$ and an origin-symmetric box $Q$, with $\cp(C)=\cp(Q)=\gamma_0$, such that, for every time step $\theta\in(0,1)$, the ultimate shapes of the discrete flows starting from $C$ and $Q$ are different from each other.
\end{itemize}
\end{theorem}

 Theorem \ref{t:nonuniq} 
 answers negatively the question raised in \cite{CF24} whether the cone capacitary measure 
determines an origin-symmetric convex body
(whereas 
the capacitary measure $\mu_K$ determines $K$ up to translations if $n\ge4$, and up to translations and dilations if $n=3$ \cite{CJL}).
Moreover, it shows that a solution need not minimize the entropy among symmetric convex bodies with the same capacity, in contrast with the case of torsion and eigenvalue
(see Remark~\ref{r:direct}).
 
\begin{figure}[ht]
\centering
\includegraphics[width=0.78\textwidth]{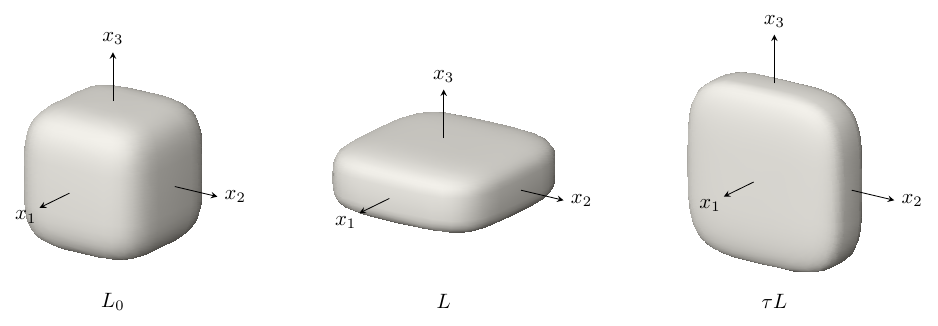}
\caption{Qualitative picture, for $n=3$, of three distinct solutions given by Theorem~\ref{t:nonuniq}.}
\label{fig:nonuniq}
\end{figure}

 By the rigidity result of \cite{CF24} for $f$ constant, the weight $f$ in Theorem~\ref{t:nonuniq} cannot be constant.
In our proof (Section~\ref{sec:nonuniq}), we construct $f$ as a function  concentrated near $\pm e_1,\dots,\pm e_n$, and then we 
set up a   symmetry-breaking argument based on
Theorem~\ref{t:A}, which involves again the behaviour of capacity on flat bodies: a box $Q$ which is thin in the direction $e_n$ may have the same capacity as a cube $C$.
Since $h_Q$ is small near $\pm e_n$, where $f$ is concentrated, $Q$ has lower entropy than every body with the same capacity which is invariant
under the symmetries of the cube. As the entropy decreases along the discrete flow, no limit point of the flow starting from $Q$ is invariant; if $L$ is one of them,
its image $\tau L$ under the exchange of $x_1$ and $x_n$ is a further solution. The flow starting from $C$, instead, keeps the
symmetries of the cube, so that all its limit points are invariant; let $L_0$ be one of them. Thus $L_0$, $L$ and $\tau L$ are three distinct solutions with the same capacity:
$L_0$ is an ultimate shape of the cube, while $L$ and $\tau L$ are ultimate shapes of the flat boxes $Q$ and $\tau Q$ (see Figure~\ref{fig:nonuniq}). More precisely, the images of $L$ under the exchanges of $x_i$ and $x_n$, $i=1,\dots,n$, are $n$ distinct solutions, one for each coordinate axis, so that together with $L_0$ we obtain $n+1$ solutions.

  As we shall see in  Subsection  \ref{ss:intro-reg} below,
the solutions in Theorem~\ref{t:nonuniq} are smooth, so that non-uniqueness holds also among smooth bodies.

\subsection{Regularity of the ultimate shapes}\label{ss:intro-reg}

 We now turn to the regularity of the ultimate shapes. Our starting observation is that the logarithmic structure can be frozen:
if $K$ is an ultimate shape, \eqref{f:weq} says that $K$ solves the (non-logarithmic) Minkowski problem for $\F$ with density $\cF f/h_K$, namely
$\fvm_K=(\cF f/h_K)\,\Hs$, and this density is bounded between two positive constants by Theorem~\ref{t:A}(iii). Therefore the regularity of the
ultimate shapes follows from a regularity result for Minkowski problems with densities bounded between two positive constants.

The Minkowski problems for the eigenvalue and for capacity were solved by Jerison \cite{Je, Je96}, and the one for torsion by Colesanti and
Fimiani \cite{CoFi}; $L^p$ and Orlicz versions in the torsional case are studied in \cite{CD20, HL21, Z20}. The regularity of the solutions was
proved by Jerison for capacity \cite{Je96}, and by Colesanti et al.\ for $\pp$-capacity with $1<\pp<2$ \cite{CNSXYZ}. For the eigenvalue, Jerison
remarked at the end of \cite{Je} that the regularity theory ``can be proved in a way similar to the corresponding regularity theory for Green's
function on the exterior and interior'', without giving a  detailed proof, and for torsion we are not aware of any complete regularity result.
 For the eigenvalue, we work out the proof in detail along the lines indicated by Jerison, and for torsion we follow the same method;
we obtain the following result,  where $\fvm_V$ denotes the first variation measure of a bounded convex set $V$.

\begin{theorem}\label{t:B}
Let $n\ge2$, $\F\in\{\tor,\lambda_1\}$, and let $V\subset\R^n$ be a bounded convex domain such that
\[
\fvm_V=g\,\Hs\,,\qquad 0<c_0\le g\le C_0\,.
\]
Then $\partial V$ is strictly convex and of class $C^{1,\beta}$ for some $\beta\in(0,1)$, and $|\nabla u|$ is bounded away from zero on $\partial V$,
where $u$ is the torsion function or the first eigenfunction of $V$.
The exponent $\beta$, the $C^{1,\beta}$ norm of $\partial V$ and the lower bound for $|\nabla u|$ depend only on $n$, $c_0$, $C_0$, and on the inradius and the circumradius of $V$.
If moreover $g\in C^{k,\gamma}(\sphere)$ for some $k\ge0$ and $\gamma\in(0,1)$, then $\partial V\in C^{k+2,\gamma}$.
\end{theorem}

 The proof follows Jerison's approach to the capacitary Minkowski problem \cite{Je96}. Its core is a doubling property of
$|\nabla u|^2\,d\haus$ on slices of $\partial V$, namely on the portions of $\partial V$ cut off by hyperplanes.
Such a property was proved by Jerison for the harmonic measure in \cite[Theorem~2]{Je91}, while for capacity only a weaker estimate, with a weight, holds \cite[Theorem~6.5]{Je96}.
By following the argument in \cite{Je91}, we show that $|\nabla u|^2\,d\haus$ is doubling on the slices of every bounded convex domain, independently of any equation (Proposition~\ref{t:doubling}).
The main tool is an inequality between the values of $u$ at points which correspond to each other under a homothety (Lemma~\ref{l:homot}). It follows from the concavity of a suitable power of $u$, which is
classical for the torsion function \cite{Ken85}, and has been recently proved by Lu and Tuerkoen \cite{LT26} for the eigenfunction.  Strict convexity then follows from the extremal point
theorem of Guti\'errez and Hartenstine \cite{GH03}, and $C^{1,\beta}$ regularity from Caffarelli's theory \cite{Caf91}; together they give the lower bound for $|\nabla u|$
(Proposition~\ref{t:C1beta}).

For the ultimate shapes, Theorem~\ref{t:B}, combined with the $C^0$ bounds and a bootstrap argument, gives the following result. For capacity, where
$|\nabla u|$ is bounded from below on every convex body (Lemma~\ref{l:hopf}), the role of Theorem~\ref{t:B} is played by Jerison's regularity
theory \cite{Je96}.

\begin{theorem}\label{t:C}
Let $f\in C^\infty(\sphere)$ be even and strictly positive, and let $\F\in\{\tor,\lambda_1\}$ and $n\ge2$, or $\F=\cp$ and $n\ge3$.
Then every origin-symmetric solution of~\eqref{f:weq} has $C^\infty$ boundary, with Gauss curvature bounded between two positive constants.
In particular, the limit points of the discrete flow of Theorem~\ref{t:A} are smooth.
\end{theorem}

\smallskip

We conclude by observing that our results for capacity extend, to some extent, to the $\pp$-capacity. 
Recall that the $\pp$-capacity of a compact set $L\subset\R^n$ is defined by
\[
\cpp(L):=\inf\Big\{\int_{\R^n}|\nabla v|^{\pp}\,dx:\ v\in C^\infty_c(\R^n),\ v\ge1\text{ on }L\Big\}\,, \qquad 1<\pp<n \,,
\]
and the $\pp$-capacitary measure of a convex body $K$ is  the push-forward through the Gauss map of the measure
$|\nabla u|^{\pp}\,d\haus$, where $u$ is the $\pp$-equilibrium
potential of $K$, namely the $\pp$-harmonic function in $\R^n\setminus K$ which equals $1$ on $\partial K$ and vanishes at infinity \cite{CNSXYZ}.
For $\pp=2$ we recover the capacity and the capacitary measure. The failure of the logarithmic Brunn--Minkowski inequality in Theorem~\ref{t:D} holds for every $1<\pp<n$, with the same proof
(Remark~\ref{r:pcapnonuniq}). For $n\ge3$ and $1<\pp\le2$, Theorems~\ref{t:A}, \ref{t:nonuniq} and~\ref{t:C} extend to $\cpp$ with minor modifications
in the proofs, which we indicate in Remark~\ref{r:pcap} for Theorems~\ref{t:A} and~\ref{t:C}, and in Remark~\ref{r:pcapnonuniq} for Theorem~\ref{t:nonuniq}.
The restriction $\pp\le2$ ensures that compact subsets of $(n-2)$-planes have zero $\pp$-capacity, which is needed to exclude the collapse
of the discrete flow; the case $\pp>2$ remains open. 

\medskip 
\textbf{Plan of the paper.}
In Section~\ref{sec:prel} we collect the properties of the three functionals,  we compute the conservation of the energy and the dissipation of the entropy along the flow~\eqref{f:flow},  and we prove $C^0$ estimates
for symmetric bodies. For torsion and eigenvalue, Theorems~\ref{t:A} and~\ref{t:E} are proved in Section~\ref{sec:exist}.
For capacity, Theorem~\ref{t:A} is proved in Section~\ref{sec:cap}, and Theorems~\ref{t:D} and~\ref{t:nonuniq} in Section~\ref{sec:nonuniq}.
Section~\ref{sec:reg} is devoted to regularity: we prove Theorems~\ref{t:B} and~\ref{t:C} for torsion and eigenvalue, and Theorem~\ref{t:C} for capacity.

\section{Preliminaries}\label{sec:prel}

\textbf{Notation.}
We denote by $\omega_k$ the Lebesgue measure of the unit ball of $\R^k$, and we write $|\sphere|:=\haus(\sphere)=n\,\omega_n$.
Integrals over $\sphere$ are taken with respect to $\haus$ when the measure is not indicated, and the symbol $\dashint$ denotes the average. By $B_r(x)$ we denote the open ball of $\R^n$ with centre $x$ and radius $r$, and we set $B_r:=B_r(0)$.
For a non-empty compact convex set $K\subset\R^n$, we denote by $h_K(x):=\max_{y\in K}x\cdot y$, $x\in\sphere$, its support function.
A {\it convex body} is a compact convex set with non-empty interior; for a convex body $K$ we use
the same symbol for a functional of $K$ and of $\interior K$.
A compact convex set $K$ is \emph{symmetric} if $K=-K$; in this case $h_K$ is even and non-negative, and $h_K>0$ on $\sphere$ if and only if $K$ is a convex body.
 We use the same symbol $h_K$ for the $1$-homogeneous extension of $h_K$ to $\R^n$, and $\nabla h_K$ denotes its Euclidean gradient. The function $h_K$ is differentiable at $x\in\sphere$ if and only if the face of $K$ with outer
normal $x$ is a single point, and then $\nabla h_K(x)$ is this point \cite[Corollary~1.7.3]{Sch2}.
For $g\in C(\sphere)$ with $g>0$ we let $B[g]:=\{x\in\R^n:\ x\cdot X\le g(X)\ \forall X\in\sphere\}$ be the Wulff shape of $g$.
It is a convex body with $0\in\interior B[g]$ and $h_{B[g]}\le g$, and $B[h_K]=K$ if $0\in\interior K$.
 The same definition makes sense for $g\in C(\sphere)$ with $g\ge0$: then $B[g]$ is a compact convex set containing $0$, and $B[h_L]=L$
for every compact convex set $L$ with $0\in L$.
If $B_r(0)\subset K\subset B_R(0)$ and $\psi\in C(\sphere)$, $\psi\not\equiv0$, then
\begin{equation}\label{f:wulff}
\|h_{B[h_K+t\psi]}-h_K\|_\infty\le\frac{R\max|\psi|}{r}\,|t|\qquad\text{for }|t|\le\frac{r}{2\max|\psi|}\,,
\end{equation}
see \cite[Lemma~4.3]{CoFi}, \cite[Lemma~3.2]{Je}.

\subsection{Properties of the variational energies}

Let $\Omega$ be a bounded convex domain. We recall the definitions of the three functionals and of the corresponding ground states, which we always denote by $u=u_\Omega$.
\begin{itemize}[leftmargin=1.2em]
\item[--] The \emph{torsional rigidity} of $\Omega$ is $\tor(\Omega)=\int_\Omega u$, where $u$ is the torsion function, namely the solution to
$-\Delta u=1$ in $\Omega$, $u=0$ on $\partial\Omega$.
\item[--] The \emph{first Dirichlet eigenvalue} of $\Omega$ is $\lambda_1(\Omega)=\int_\Omega|\nabla u|^2$, where $u$ is the first eigenfunction, namely the positive solution to
$-\Delta u=\lambda_1(\Omega)\,u$ in $\Omega$, $u=0$ on $\partial\Omega$, normalized by $\int_\Omega u^2=1$.
\item[--] The \emph{Newtonian capacity} of $\Omega$, for $n\ge3$, is $\cp(\Omega)=\int_{\R^n\setminus\overline\Omega}|\nabla u|^2$, where $u$ is the equilibrium potential of $\overline\Omega$, namely the solution to
$\Delta u=0$ in $\R^n\setminus\overline\Omega$, $u=1$ on $\overline\Omega$, $u\to0$ at infinity.
Equivalently, $u(x)=\cp(\Omega)\,a_n|x|^{2-n}+O(|x|^{1-n})$ as $|x|\to+\infty$, where $a_n|x|^{2-n}$ is the fundamental solution of the Laplacian (this is the normalization of \cite{Je96}).
More generally, the capacity of a compact set $L\subset\R^n$ is defined by $\cp(L)=\inf\big\{\int_{\R^n}|\nabla v|^2\,dx:\ v\in C^\infty_c(\R^n),\ v\ge1\text{ on }L\big\}$.
\end{itemize}
In each of the three cases, $\nabla u$ has a non-tangential limit at $\haus$-a.e.\ point of $\partial\Omega$ (from inside for $\tor,\lambda_1$, from outside for $\cp$). This allows us to define the \emph{first variation measure} of $\Omega$ as the Borel measure on $\sphere$
\[
\fvm_\Omega(E):=\int_{\nu_\Omega^{-1}(E)}|\nabla u|^2\,d\haus\,,
\]
where $\nu_\Omega$ is the Gauss map. In particular, if $\partial\Omega$ is  of class $C^2$ with positive Gauss curvature, then $\fvm_\Omega=\frac{|\nabla u(\nabla h)|^2}{\curv}\,\Hs$.
 As in \cite{CF24}, the measure $h_{\Omega}\,\mu_\Omega$ is called the \emph{cone variational measure} of $\Omega$.
For $\F=\cp$, the measures $\mu_\Omega$ and $h_\Omega\,\mu_\Omega$ are also called \emph{capacitary measure} and \emph{cone capacitary measure}, respectively.

The three functionals are homogeneous under dilations, with degree $\hd$ given respectively by
\[
\hd=n+2\ \text{ for $\tor$}\,,\qquad \hd=-2\ \text{ for $\lambda_1$}\,,\qquad \hd=n-2\ \text{ for $\cp$}\,.
\]
To treat them in a unified way, we shall work with the $1$-homogeneous functional
\[
\J(\Omega):=\F(\Omega)^{1/\hd}\,.
\]

In the next two propositions we collect the properties which will be used in the sequel, respectively for the interior functionals $\F\in\{\tor,\lambda_1\}$
and for capacity. In the latter case, some of them are stated for compact convex sets, possibly with empty interior (contrary to what happens for the
interior functionals, convex sets of dimension $n-1$ are not negligible for capacity).

\begin{proposition}[Interior functionals]\label{p:F}
Let $\F\in\{\tor,\lambda_1\}$, and let $\Omega$ be a bounded convex domain.
\begin{itemize}
\item[(i)] For torsion, $|\nabla u|\le\frac12\diam(\Omega)$ in $\Omega$, and hence $\tor(\Omega)\le\frac14\diam(\Omega)^2|\Omega|$.
For the eigenvalue, $|\nabla u|\le\frac12\lambda_1\|u\|_\infty\diam(\Omega)$ a.e.\ on $\partial\Omega$.
\item[(ii)] $\int_{\sphere}h_{\Omega}\,d\fvm_\Omega=|\hd|\,\F(\Omega)$.
\item[(iii)] $\F$ and $\fvm$ are invariant under translations, $\F(s\Omega)=s^{\hd}\F(\Omega)$ for $s>0$, and $\J$ is increasing with respect
to inclusion, strictly for convex bodies.
\item[(iv)] If $\overline{\Omega_i}\to\overline\Omega$ in the Hausdorff metric, then $\F(\Omega_i)\to\F(\Omega)$ and $\fvm_{\Omega_i}\rightharpoonup \fvm_\Omega$ weakly.
\item[(v)] If $0\in\Omega$ and $\psi\in C(\sphere)$, then
\[
\frac{d}{dt}\log\J\big(B[h_\Omega+t\psi]\big)\Big|_{t=0}=\frac{1}{|\hd|\,\F(\Omega)}\int_{\sphere}\psi\,d\fvm_\Omega\,.
\]
\item[(vi)] $\J$ is concave with respect to Minkowski addition of convex bodies, with equality only for homothetic bodies.
\item[(vii)] If $\Omega_i\subset B_R(0)$ and $\overline{\Omega_i}$ converge in the Hausdorff metric to a set with empty interior, then $\J(\Omega_i)\to0$.
More precisely, $\lambda_1(\Omega)\ge\pi^2/w^2$, where $w$ is the minimal width of $\Omega$.
\end{itemize}
\end{proposition}

\begin{proof}
(i) For torsion, the gradient bound is proved in \cite[Lemma~2.3]{CoFi}{} (where the torsion function is normalized by $\Delta u=-2$), and the bound on $\tor$ follows by integration, since $\tor(\Omega)=\int_\Omega|\nabla u|^2$.
For the eigenvalue, the function  $\lambda_1\|u\|_\infty u_\tor-u$ is superharmonic and vanishes on $\partial\Omega$, so that
 $u\le\lambda_1\|u\|_\infty u_\tor$, and the claim follows from the bound for $u_\tor$. The existence of non-tangential limits
is proved in \cite[Proposition~2.5]{CoFi} for torsion; for the eigenvalue, the measure $\fvm_\Omega$ is introduced in \cite[(7.2)]{Je} as in the case of capacity, for which non-tangential limits are given by \cite[Theorem~1.7]{Je96}.

(ii)  See \cite[Theorem~3.1 and Corollary~3.2]{CoFi} for torsion; for the eigenvalue, the formula is stated in \cite[Section~7]{Je}, as the counterpart of \cite[(1.3) and Proposition~1.5]{Je96} for capacity.

Statement (iii) is elementary.

(iv) For torsion, see \cite[(3.1), Theorem~3.8, Lemma~3.11]{CoFi}. The following argument, based on (v) and (vi) below, covers both functionals. By (iii) we may assume that $0\in\Omega$, and then $\F(\Omega_i)\to\F(\Omega)$ by comparison with the dilates of $\Omega$.
For $q\in C(\sphere)$ with $q>0$ set $P(q):=\log\J(B[q])$. By (iii) and (vi), $P$ is concave, since $(1-t)B[q]+tB[q']\subset B[(1-t)q+tq']$, and it is continuous, again by comparison with dilates. Hence, for $\psi\in C(\sphere)$ and $t>0$ small, statement (v) gives
\[
\frac{P(h_{\Omega_i}+t\psi)-P(h_{\Omega_i})}t\le\frac{1}{|\hd|\,\F(\Omega_i)}\int_{\sphere}\psi\,d\fvm_{\Omega_i}\le\frac{P(h_{\Omega_i})-P(h_{\Omega_i}-t\psi)}t\,.
\]
Letting first $i\to\infty$ and then $t\downarrow0$, by (v) both the left-hand side and the right-hand side converge to $\frac{1}{|\hd|\,\F(\Omega)}\int_{\sphere}\psi\,d\fvm_\Omega$, and the claim follows.

(v) For torsion, \cite[Theorem~4.1 and Corollary~4.2]{CoFi} gives $\frac{d}{dt}\tor=\int_{\sphere}\psi\,d\mu$; for the eigenvalue,
$\frac{d}{dt}\lambda_1=-\int_{\sphere}\psi\,d\mu$  is stated in \cite[Theorem~7.5]{Je}, as the counterpart of \cite[Theorem~2.5]{Je} for capacity.

Statement (vi) is proved in \cite{bor1, Col2005} for torsion and in \cite{BrLi, Col2005} for the eigenvalue.

(vii) For torsion, $\tor(\Omega_i)\le\frac14\diam(\Omega_i)^2|\Omega_i|\to0$ by (i). For the eigenvalue, the lower bound follows from the one-dimensional
Poincar\'e inequality in a direction in which the width of $\Omega$ is minimal, and the minimal width of $\Omega_i$ tends to zero.
\end{proof}

\begin{proposition}[Capacity]\label{p:C}
Let $n\ge3$, and for a convex body $K$ let $u_K$ be its equilibrium potential.
\begin{itemize}
\item[(i)]  If $K$ is a convex body, then $\nabla u_K$ has a non-tangential limit at $\haus$-a.e.\ point of $\partial K$, and $|\nabla u_K|\in L^2(\partial K)$.
\item[(ii)]  If $K$ is a convex body, then $\cp(K)=\frac1{n-2}\int_{\sphere}h_K\,d\fvm_K$.
\item[(iii)] $\cp$ is monotone with respect to inclusion, translation invariant, and $\cp(sL)=s^{n-2}\cp(L)$ for $s>0$.
\item[(iv)] If compact sets $L_j$ decrease to $L$, then $\cp(L_j)\downarrow\cp(L)$; hence $\limsup_j\cp(L_j)\le\cp(L)$ whenever $L_j\to L$
in the Hausdorff metric. If $K_i\to K$ in the Hausdorff metric and $K$ is a convex body, then $\cp(K_i)\to\cp(K)$ and $\fvm_{K_i}\rightharpoonup \fvm_K$ weakly.
\item[(v)] If $K$ is a convex body with $0\in\interior K$ and $\psi\in C(\sphere)$, then
\[
\frac{d}{dt}\log\J\big(B[h_K+t\psi]\big)\Big|_{t=0}=\frac{1}{(n-2)\,\cp(K)}\int_{\sphere}\psi\,d\fvm_K\,.
\]
\item[(vi)] $\J$ is concave with respect to Minkowski addition of compact convex sets, with equality between convex bodies only for homothetic bodies.
  Consequently, if $K$ is a convex body and $L$ is a compact convex set, then
\[
 \int_{\sphere}h_L\,d\fvm_K\ \ge\ (n-2)\,\cp(K)^{\frac{n-3}{n-2}}\,\cp(L)^{\frac1{n-2}}\,.
\]
\item[(vii)] A compact subset of an affine $(n-2)$-plane has zero capacity, while an $(n-1)$-dimensional compact convex set has
positive capacity.
\item[(viii)]  If $F\in C(\sphere)$ is positive and $K=B[F]$, then $h_K\le F$, and $\fvm_K$ is concentrated on $\{h_K=F\}$.
\end{itemize}
\end{proposition}

\begin{proof}

 (i) The existence of non-tangential limits and the integrability of $|\nabla u_K|^2$ on $\partial K$ are proved in \cite[Theorem~1.7]{Je96}.

(ii) See \cite[(1.3) and Proposition~1.5]{Je96}.

Statement (iii) is elementary, while statement (iv) follows from the well-known continuity of capacity along decreasing sequences \cite[Section~4.7]{EG},
from the inclusion $L_j\subset L+\overline{B_r}$ for $j$ large and every $r>0$, and from \cite[Theorem~3.1]{Je96}.

(v) By \cite[Theorem~2.5]{Je}, $\frac{d}{dt}\cp=\int_{\sphere}\psi\,d\mu$, with the same normalization \cite[(2.2)--(2.4)]{Je}; the proof in \cite{Je} is written for $t\downarrow0$,
and the derivative from the left is obtained by replacing $\psi$ with $-\psi$.

(vi) The concavity is proved in \cite{bor2}, and the equality case in \cite{CJL}, see also \cite[Theorem~0.10]{Je96};
for compact convex sets it follows by approximation, using (iv). If $L$ is a convex body, $m(t):=\J((1-t)K+tL)$ is concave,
so that $m(1)-m(0)\le m'(0^+)$; the derivative is computed in \cite[(3.17)]{Je96}, and statement (ii) gives the stated inequality.
If $L$ has empty interior, it suffices to apply this to $L+\overline{B_r}$ and let $r\downarrow0$, by (iv).

Statement (vii) is well known: compact sets of finite $\mathcal H^{n-2}$ measure have zero capacity \cite[Section~4.7]{EG}, and an $(n-1)$-dimensional compact convex set
contains an $(n-1)$-dimensional disc, which has positive capacity.

 (viii) By Aleksandrov's lemma  \cite[Lemma~7.5.1]{Sch2}, $h_K\le F$ and the surface area measure of $K$ is concentrated
on $\{h_K=F\}$; by (i), $\fvm_K$ is absolutely continuous with respect to the surface area measure.
\end{proof}

\subsection{Conservation of the energy and dissipation of the entropy}\label{ss:flow}
For a convex body $K$ with smooth boundary and positive Gauss curvature, we denote by $\rho_K$ the density of its first variation measure, namely $\mu_K=\rho_K\,\Hs$.
Let $\Omega_t$ be a smooth solution of~\eqref{f:flow}, and write for brevity $h$ and $\rho$ in place of $h_{\Omega_t}$ and $\rho_{\Omega_t}$, so that~\eqref{f:flow} reads
$\partial_th=h-\cF f/\rho$. Below we compute the evolution of the energy $\F$ and of the entropy $\E$ along the flow. 

 By Propositions~\ref{p:F}(ii),(v) and~\ref{p:C}(ii),(v), we have
\[
\frac{d}{dt}\log\J(\Omega_t)=\frac{1}{|\hd|\F(\Omega_t)}\int_{\sphere}\partial_th\,d\mu_{\Omega_t}=\frac{1}{|\hd|\F(\Omega_t)}\Big(|\hd|\F(\Omega_t)-\cF\int_{\sphere} f\Big)\,.
\]
Hence $\F$ is conserved if and only if the initial shape $\Omega_0$ satisfies $\F(\Omega_0)=\F_0$; this motivates the choice of $\cF$ in~\eqref{f:zeta}.
In this case, by Propositions~\ref{p:F}(ii) and~\ref{p:C}(ii), the cone variational measure $h\fvm_{\Omega_t}$ has the same total mass
$|\hd|\F_0=\cF\int_{\sphere} f$ as $\cF f\,\Hs$, and this is what makes the entropy decrease: since $\partial_th/h=1-\cF f/(h\rho)$, we obtain
\begin{equation}\label{f:dissip}
\frac{d}{dt}\E(\Omega_t)=\Sint\Big(f-\frac{\cF f^2}{h\rho}\Big)
=-\frac{1}{\cF}\Sint\frac{(\cF f-h\rho)^2}{h\rho}\le0\,.
\end{equation}

Formula~\eqref{f:dissip} is the variational counterpart of the classical monotonicity of the entropy along the Gauss curvature flow, see \cite{GuanNi} and \cite[Proposition~15.22]{ACGL}.
It reflects the fact that, on the level set $\{\F=\F_0\}$, the evolution~\eqref{f:flow} is the gradient flow of the entropy
with respect to a suitable metric (recall that the Gauss curvature flow is also the steepest descent flow of the mean width, see \cite[Section~15.6.1]{ACGL}). To be more precise, let us introduce some notation. 
 Let $K$ be a symmetric convex body with smooth boundary and positive Gauss curvature, and $\F(K)=\F_0$.
On even functions $\varphi,\psi\in C^\infty(\sphere)$ we consider the scalar product
\[
\langle\varphi,\psi\rangle_K:=\frac{1}{\cF}\Sint\varphi\,\psi\,\frac{\rho_K}{h_K}\,.
\]

\begin{proposition}[Gradient-flow structure]\label{p:gradflow}
The gradient of  the entropy $\E$  in~\eqref{f:entropy} restricted to $\{\F=\F_0\}$, with respect to $\langle\cdot,\cdot\rangle_K$, is
\[
\nabla_{\F}\E(K)=\cF\,\frac{f}{\rho_K}-h_K\,.
\]
Hence~\eqref{f:flow} reads $\partial_th=-\nabla_\F\E(\Omega_t)$, its stationary points are the solutions of~\eqref{f:eq}, and
$\frac{d}{dt}\E(\Omega_t)=-\langle\partial_th,\partial_th\rangle_{\Omega_t}$, in accordance with~\eqref{f:dissip}.
\end{proposition}

\begin{proof}
For every even function $\varphi\in C^\infty(\sphere)$ and $|\e|$ small, $h_K+\e\varphi$ is the support function of a symmetric convex body $K_\e$. By Propositions~\ref{p:F}(v) and~\ref{p:C}(v), the derivative of $\F(K_\e)$ at $\e=0$ equals, up to the sign, $\int_{\sphere}\varphi\,d\mu_K$. Hence the tangent space at $K$ to the level set $\{\F=\F_0\}$ is $T_K:=\{\varphi:\ \int_{\sphere}\varphi\,d\mu_K=0\}$.
The differential of $\E$ at $K$ in the direction $\psi$ is  $\Sint f\psi/h_K$, which equals $\langle\cF f/\rho_K,\psi\rangle_K$.
The normal to $T_K$ with respect to $\langle\cdot,\cdot\rangle_K$ is $h_K$, since $\langle h_K,\psi\rangle_K$ is a multiple of $\int_{\sphere}\psi\,d\mu_K$.
Hence $\nabla_\F\E=\cF f/\rho_K-c\,h_K$, where $c$ is fixed by $\int_{\sphere}(\cF f/\rho_K-c\,h_K)\,d\mu_K=0$, i.e.\ $\cF\int_{\sphere} f=c\,|\hd|\F_0$.
Thus $c=1$.  Finally, $\frac{d}{dt}\E(\Omega_t)=\langle\nabla_\F\E(\Omega_t),\partial_th\rangle_{\Omega_t}=-\langle\partial_th,\partial_th\rangle_{\Omega_t}$,
and a direct computation shows that this coincides with the right-hand side of~\eqref{f:dissip}.
\end{proof}

\subsection{\texorpdfstring{$C^0$}{C0} estimates}\label{ss:C0}

For a symmetric convex body $K$ we set
\[
\rho_+(K):=\max_{K}|x|\,,\qquad\rho_-(K):=\min_{\sphere}h_K\,.
\]
Since $K$ is symmetric, $\rho_-(K)$ is its inradius, $2\rho_-(K)$ is its minimal width, and $B_{\rho_-(K)}(0)\subset K\subset \overline{B_{\rho_+(K)}(0)}$.

\begin{proposition}[$C^0$ estimates]\label{p:C0}
Let $f\in C(\sphere)$ be strictly positive, and let $K$ be a symmetric convex body. Then
\begin{itemize}
\item[(i)] $\E(K)\ge\log\rho_-(K)\,\Sint f$;
\item[(ii)] $\rho_+(K)\le\exp\Big(\dfrac{\E(K)+b_n\max f}{\Sint f}\Big)$, where $b_n:=-\Sint\log|x_n|\in(0,+\infty)$;
\item[(iii)] $\rho_-(K)\ge\dfrac{\tor(K)}{2\,\omega_{n-1}\,\rho_+(K)^{n+1}}$ and $\rho_-(K)\ge\dfrac{\pi}{2}\,\lambda_1(K)^{-1/2}$.
\end{itemize}
In particular, for $\F\in\{\tor,\lambda_1\}$, $a\in\R$ and $b>0$ there exist $0<\delta<D$, depending only on $n$, $f$, $a$, $b$, such that
\[
\E(K)\le a\quad\text{and}\quad\J(K)\ge b\qquad\Longrightarrow\qquad B_\delta(0)\subset K\subset B_D(0)\,.
\]
\end{proposition}

\begin{proof}
Statement (i) follows from $h_K\ge\rho_-(K)$.

(ii) Let $\xi\in K$ with $|\xi|=\rho_+(K)$. Since $\pm\xi\in K$, we have $h_K(x)\ge|\xi\cdot x|$. Hence
\begin{align*}
\E(K)&\ge\Sint f(x)\log|\xi\cdot x|=\log\rho_+(K)\Sint f+\Sint f(x)\log\Big|\frac{\xi}{|\xi|}\cdot x\Big|\\
&\ge\log\rho_+(K)\Sint f-b_n\max f\,,
\end{align*}
where we used the rotation invariance of $\Hs$ and the inequality $\log|\cdot|\le0$ on $[-1,1]$.

(iii) Let $e\in\sphere$ be a direction in which the width of $K$ attains its minimal value $2\rho_-$. Since the projection of $K$ onto $e^\perp$ lies in a ball of radius $\rho_+$, we have
$|K|\le2\omega_{n-1}\rho_+^{n-1}\rho_-$. By Proposition~\ref{p:F}(i), $\tor(K)\le\frac14\diam(K)^2|K|\le\rho_+^2|K|$, which gives the lower bound for $\rho_-(K)$ in terms of $\tor(K)$. The lower bound in terms of $\lambda_1(K)$ follows from Proposition~\ref{p:F}(vii) with $w=2\rho_-$.
\end{proof}

\section{\texorpdfstring{Torsion and eigenvalue: proofs of Theorems~\ref{t:A} and~{\ref{t:E}}}{Torsion and eigenvalue: proofs of Theorems 1 and 2}}\label{sec:exist}

In this section $\F\in\{\tor,\lambda_1\}$ and $n\ge2$.
 We first construct the discrete flow (Subsection~\ref{ss:constr}). We then show that the entropy decreases along the flow, with an explicit
dissipation, which yields uniform bounds (Subsection~\ref{ss:dissip}), and we derive the Euler--Lagrange equation of each step away from the obstacle
(Subsection~\ref{ss:EL}). Finally, we combine these facts to show that the limit points of the flow are solutions of~\eqref{f:weq}, and we
conclude the proofs of Theorems~\ref{t:A} and~\ref{t:E} (Subsection~\ref{ss:long}).

We fix an even, strictly positive function $f\in C(\sphere)$ and a symmetric convex body $K_0$, set $\F_0:=\F(K_0)$, $\J_0:=\J(K_0)$, and fix a time step $\theta\in(0,1)$.

\subsection{Construction of the discrete flow}\label{ss:constr}

For a symmetric convex body $K$ we set
\begin{gather*}
\Phi_K(L):=\int_{\sphere}f\,\log\big(h_K-(1-\theta)h_L\big)\,\dHs\in[-\infty,+\infty)\,,\\
\mathcal A_K:=\Big\{L\ \text{convex body}:\ \J(L)\ge\J_0,\ (1-\theta)L\subset K\Big\}\,.
\end{gather*}
 Notice that the convex bodies $L\in\mathcal A_K$ are not necessarily symmetric and,
in general, the condition $0\in L$ is not required, so that $h_L$ may take negative values, while by definition 
 $h_K-(1-\theta)h_L\ge0$ for every $L\in\mathcal A_K$. 
 The constraint  on $\J$ reads respectively 
$\tor(L)\ge\tor(K_0)$ for torsion, and  $\lambda_1(L)\le\lambda_1(K_0)$ for the eigenvalue.

\begin{lemma}[Existence and uniqueness of the maximizer]\label{l:step}
Let $K$ be a symmetric convex body with $\J(K)\ge\J_0$. Then $\Phi_K$ has a unique maximizer $M$ on $\mathcal A_K$.
Moreover, $M$ is symmetric, $\Phi_K(M)\ge\Phi_K(K)>-\infty$, and $\J(M)=\J_0$.
\end{lemma}

\begin{proof}
\emph{Existence.} Since $0\in\interior K$, we have $K\in\mathcal A_K$ and $\Phi_K(K)=\int_{\sphere} f\log(\theta h_K)>-\infty$.
Every $L\in\mathcal A_K$ satisfies $L\subset(1-\theta)^{-1}K$;
since $K=-K$ and $h_L(x)+h_L(-x)\ge0$, this gives $(1-\theta)|h_L|\le h_K$, so that $0\le h_K-(1-\theta)h_L\le2h_K$ and the integrands
of $\Phi_K$ are bounded above by $f\log(2\max h_K)$.
Let $(L_i)$ be a maximizing sequence. By the Blaschke selection theorem, $L_i\to L^*$ in the Hausdorff metric
up to a subsequence. By Proposition~\ref{p:F}(vii) and (iv), $L^*$ has non-empty interior and $\J(L^*)\ge\J_0$; clearly $(1-\theta)L^*\subset K$.
Since $h_{L_i}\to h_{L^*}$ uniformly, Fatou's lemma gives $\limsup_i\Phi_K(L_i)\le\Phi_K(L^*)$.

\smallskip
\emph{Uniqueness.} Let $M_1,M_2$ be maximizers and $M:=\frac12(M_1+M_2)$, so that $h_M=\frac12(h_{M_1}+h_{M_2})$.
Clearly $(1-\theta)M\subset K$, and $\J(M)\ge\J_0$ by Proposition~\ref{p:F}(vi), so $M\in\mathcal A_K$.
Since $\Phi_K(M_i)>-\infty$ and $\log$ is strictly concave, $\Phi_K(M)>\frac12(\Phi_K(M_1)+\Phi_K(M_2))$ unless
$h_{M_1}=h_{M_2}$. Hence $M_1=M_2$.

\smallskip

\emph{Symmetry.} Since $K=-K$ and $f$ is even, $\Phi_K(-L)=\Phi_K(L)$ and $-L\in\mathcal A_K$ whenever $L\in\mathcal A_K$.
Hence $-M$ is also a maximizer, and $M=-M$.

\smallskip

\emph{Active constraint.} If $\J(M)>\J_0$, then $M_\e:=(1-\e)M\in\mathcal A_K$ for small $\e>0$, since $\J$ is $1$-homogeneous.
Since $h_M>0$, we have $h_K-(1-\theta)h_{M_\e}>h_K-(1-\theta)h_M$, hence $\Phi_K(M_\e)>\Phi_K(M)$, a contradiction.
\end{proof}

\begin{definition}[Discrete flow for torsion and eigenvalue]\label{d:scheme}
Given $K_0$, we define recursively $K_{j+1}$ as the maximizer of $\Phi_{K_j}$ on $\mathcal A_{K_j}$.
\end{definition}

By Lemma~\ref{l:step}, every $K_j$ is a symmetric convex body with $\F(K_j)=\F_0$.

\begin{remark}[The discrete flow as an implicit Euler scheme]\label{r:euler}
The discrete flow defined above can be interpreted, formally, as an implicit Euler scheme. Indeed, 
if the obstacle is not touched, namely if $h_{K_j}-(1-\theta)h_{K_{j+1}}\ge c>0$ on $\sphere$, then Lemma~\ref{l:EL} below gives
$\big(h_{K_j}-(1-\theta)h_{K_{j+1}}\big)\,\mu_{K_{j+1}}=\cF_j\,f\Hs$ for a constant  $\cF_j>0$.
For smooth bodies this amounts to
\[
\frac{h_{j+1}-h_j}{\theta}=h_{j+1}-\frac{\cF_j}{\theta}\,f\,\frac{\curv}{|\nabla u|^2}\,,
\]
which is  the implicit Euler scheme for~\eqref{f:flow}, in which the multiplier is fixed by the constraint $\F=\F_0$.
 By the proof of Lemma~\ref{t:exist}, applied to every subsequence, $h_{K_j}-h_{K_{j+1}}\to0$ uniformly, so that $h_{K_j}-(1-\theta)h_{K_{j+1}}\ge\theta\delta/2$ for $j$ large,
with $\delta$ as in Lemma~\ref{l:discunif}, and   $\cF_j/\theta\to\cF$  as $j\to+\infty$ (see Step~5 in the proof of Lemma~\ref{t:exist}).
If \eqref{f:flow} admits a smooth solution on a finite time interval, we expect that the discrete flow converges to it as $\theta\downarrow0$, by standard arguments (see for instance \cite[Theorem~3.3]{GOPT02} and \cite{Lun95}); we do not pursue this point here.
\end{remark}

\begin{remark}[The discrete flow as a minimizing movement]\label{r:minmov}
Each step of the discrete flow is a minimizing movement for $\E$, in the sense of De Giorgi \cite{AGS08}, with the squared distance replaced
by a non-symmetric cost. Indeed, for symmetric
convex bodies $K$ and $L\in\mathcal A_K$, set
\[
D_\theta(L,K):=\Sint f\Big[\log h_K-(1-\theta)\log h_L-\theta\log\frac{h_K-(1-\theta)h_L}{\theta}\Big]\,.
\]
Since $h_K$ is the convex combination, with weights $1-\theta$ and $\theta$, of $h_L$ and $\frac{h_K-(1-\theta)h_L}{\theta}$, the
concavity of $\log$ gives $D_\theta(L,K)\in[0,+\infty]$, and a second order expansion gives, for $L$ close to $K$,
\[
\frac{1}{1-\theta}\,D_\theta(L,K)\approx\frac{1}{2\theta}\Sint f\Big(\frac{h_K-h_L}{h_L}\Big)^2\,,
\]
which may be viewed as a squared distance between $L$ and $K$ divided by twice the time step. Moreover, a direct computation gives
\[
\E(L)+\frac{1}{1-\theta}\,D_\theta(L,K)=\frac{1}{1-\theta}\Big[\E(K)+\theta\log\theta\Sint f\Big]-\frac{\theta}{(1-\theta)|\sphere|}\,\Phi_K(L)\,.
\]
Therefore $K_{j+1}$, which is symmetric by Lemma~\ref{l:step}, minimizes $\E(L)+\frac{1}{1-\theta}D_\theta(L,K_j)$ among symmetric
convex bodies $L\in\mathcal A_{K_j}$.  This is a convex problem, since $\Phi_{K_j}$ is concave with respect to Minkowski addition
and $\mathcal A_{K_j}$ is convex by Proposition~\ref{p:F}(vi).
\end{remark}

\subsection{Entropy dissipation and uniform bounds}\label{ss:dissip}

For $a>0$ and $b\ge0$ we set
\[
\Gamma_\theta(a,b):=\log\big((1-\theta)a+\theta b\big)-(1-\theta)\log a-\theta\log b\in[0,+\infty]\,,
\]
with $\Gamma_\theta(a,0)=+\infty$. By the strict concavity of $\log$, $\Gamma_\theta(a,b)=0$ if and only if $a=b$,
and $\Gamma_\theta$ is continuous on $(0,+\infty)\times[0,+\infty)$ with values in $[0,+\infty]$.
For $b$ close to $a$, $\Gamma_\theta(a,b)\approx\frac{\theta(1-\theta)}{2}\big(\frac{b-a}{a}\big)^2$;  along the discrete flow, $(b-a)/a$ is, to first order, the discrete
time derivative of $-\log h$, and~\eqref{f:discent} below is the discrete counterpart of~\eqref{f:dissip}.

\begin{lemma}[Entropy dissipation]\label{l:discent}
For every $j\ge0$, setting $g_j:=h_{K_j}-(1-\theta)h_{K_{j+1}}$, we have
\begin{equation}\label{f:discent}
\int_{\sphere}f\,\Gamma_\theta\big(h_{K_{j+1}},g_j/\theta\big)\,\dHs\le(1-\theta)\,|\sphere|\,\big[\E(K_j)-\E(K_{j+1})\big]\,.
\end{equation}
In particular, $j\mapsto\E(K_j)$ is non-increasing.
\end{lemma}

\begin{proof}
Write $K=K_j$, $M=K_{j+1}$, $a:=h_M>0$ and $b:=g_j/\theta$. Then $h_K=(1-\theta)a+\theta b$, so
$\log h_K=(1-\theta)\log a+\theta\log b+\Gamma_\theta(a,b)$.
Multiplying by $f$ and integrating, we get
\[
|\sphere|\,\E(K)=(1-\theta)|\sphere|\,\E(M)+\theta\Big[\Phi_K(M)-\log\theta\int_{\sphere} f\Big]+\int_{\sphere} f\,\Gamma_\theta(a,b)\,.
\]
The competitor $K\in\mathcal A_K$ gives $\Phi_K(M)\ge\Phi_K(K)=\log\theta\int_{\sphere} f+|\sphere|\,\E(K)$.
Inserting this inequality into the previous identity, we obtain $(1-\theta)|\sphere|\,(\E(K)-\E(M))\ge\int_{\sphere} f\,\Gamma_\theta(a,b)$.
\end{proof}

\begin{lemma}[Uniform bounds]\label{l:discunif}
There exist $0<\delta<D$, depending only on $n$, $f$, $\J_0$ and $\E(K_0)$, such that
$B_\delta(0)\subset K_j\subset B_D(0)$ and $\E(K_j)\ge\log\delta\Sint f$ for every $j\ge0$.
\end{lemma}

\begin{proof}
By Lemmas~\ref{l:step} and~\ref{l:discent}, $\J(K_j)=\J_0$ and $\E(K_j)\le\E(K_0)$. The claim follows from  Proposition~\ref{p:C0}.
\end{proof}

\subsection{The Euler--Lagrange equation away from the obstacle}\label{ss:EL}

\begin{lemma}[Euler--Lagrange equation]\label{l:EL}
Let $K$ be as in Lemma~\ref{l:step}, let $M$ be the maximizer of $\Phi_K$ on $\mathcal A_K$, and assume that
$g:=h_K-(1-\theta)h_M\ge c>0$ on $\sphere$. Then
\begin{equation}\label{f:EL}
g\,\mu_M=\frac{\int_{\sphere}g\,d\mu_M}{\int_{\sphere}f}\;f\,\Hs\qquad\text{as Borel measures on }\sphere\,.
\end{equation}
\end{lemma}

\begin{proof}
Let $\psi\in C(\sphere)$ and $W_t:=B[h_M+t\psi]$ for $|t|$ small, so that $W_0=M$.
By Proposition~\ref{p:F}(v) and~\eqref{f:wulff}, $t\mapsto\log\J(W_t)$ is differentiable at $0$ with derivative $\frac{1}{|\hd|\F_0}\int_{\sphere}\psi\,d\mu_M$,
and $\|h_{W_t}-h_M\|_\infty\le C|t|$. Set
\[
s(t):=\frac{\J_0}{\J(W_t)}\,,\qquad K_t:=s(t)\,W_t\,.
\]
Then $s(0)=1$, $\J(K_t)=\J_0$, and $s'(0)=-\frac{1}{|\hd|\F_0}\int_{\sphere}\psi\,d\mu_M$.
Since $h_{K_t}\to h_M$ uniformly and $g\ge c$, we have $K_t\in\mathcal A_K$ for $|t|$ small.
Moreover,  $h_{K_t}\le s(t)(h_M+t\psi)$, so the function  $\chi(t):=\int_{\sphere} f\log\big(h_K-(1-\theta)s(t)(h_M+t\psi)\big)$ satisfies
$\chi(t)\le\Phi_K(K_t)\le\Phi_K(M)=\chi(0)$.
By dominated convergence, $\chi$ is differentiable at $0$, so $\chi'(0)=0$:
\[
\int_{\sphere}f\,\frac{s'(0)h_M+\psi}{g}\,\dHs=0\,,\quad\text{i.e.}\quad
\int_{\sphere}\psi\,\frac fg\,\dHs=\lambda\int_{\sphere}\psi\,d\mu_M\,,
\]
where  $\lambda:=\frac{1}{|\hd|\F_0}\int_{\sphere}\frac{fh_M}{g}\,\dHs>0$.
Since $\psi$ is arbitrary,  $f\Hs=\lambda g\mu_M$. Integrating over $\sphere$ gives the value of  $\lambda$.
\end{proof}

\subsection{Long-time behaviour}\label{ss:long}

\begin{lemma}[Limit points]\label{t:exist}
Let $(K_j)$ be the discrete flow of Definition~\ref{d:scheme}, and let $\delta$ and $D$ be as in Lemma~\ref{l:discunif}.
Then every subsequence of $(K_j)$ has a further subsequence converging in the Hausdorff metric to a symmetric convex body $L$
with $B_\delta(0)\subset L\subset\overline{B_D(0)}$, which is a solution of~\eqref{f:weq} with $\F(L)=\F_0$.
\end{lemma}

\begin{proof}
We proceed in five steps.

\smallskip
\textit{Step 1: dissipation.}
By Lemmas~\ref{l:discent} and~\ref{l:discunif}, $\E(K_j)$ is non-increasing and bounded from below.
Summing~\eqref{f:discent}, $\sum_j\int_{\sphere} f\,\Gamma_\theta(h_{K_{j+1}},g_j/\theta)<\infty$, so these integrals tend to $0$.

\smallskip
\textit{Step 2: compactness.}
By Lemma~\ref{l:discunif} and the Blaschke selection theorem, along a subsequence of the given one,
$K_j\to K_\infty$ and $K_{j+1}\to L$ in the Hausdorff metric, with $\overline{B_\delta(0)}\subset K_\infty, L\subset\overline{B_D(0)}$ symmetric.
By Proposition~\ref{p:F}(iv), $\F(L)=\F_0$. Moreover, $h_{K_{j+1}}\to h_L\ge\delta$ and $g_j/\theta\to b:=(h_{K_\infty}-(1-\theta)h_L)/\theta\ge0$ uniformly.

\smallskip
\textit{Step 3: the limit is a fixed point.}
By the continuity of $\Gamma_\theta$ and Fatou's lemma, $\int_{\sphere} f\,\Gamma_\theta(h_L,b)\le\liminf_j\int_{\sphere} f\,\Gamma_\theta(h_{K_{j+1}},g_j/\theta)=0$.
Hence $b=h_L$, i.e.\ $h_{K_\infty}=h_L$, and $g_j\to\theta h_L\ge\theta\delta$ uniformly.

\smallskip
\textit{Step 4: the obstacle is not touched for $j$ large.}
Since $g_j\ge\theta\delta/2$ for $j$ large, Lemma~\ref{l:EL} gives
$g_j\,\mu_{K_{j+1}}=\frac{\int_{\sphere} g_j\,d\mu_{K_{j+1}}}{\int_{\sphere} f}\,f\,\Hs$.

\smallskip
\textit{Step 5: passage to the limit.}
By Proposition~\ref{p:F}(iv), $\mu_{K_{j+1}}\rightharpoonup \mu_L$ weakly, and by Proposition~\ref{p:F}(ii) we have the uniform bound $\mu_{K_{j+1}}(\sphere)\le|\hd|\F_0/\delta$.
Since $g_j\to\theta h_L$ uniformly, $g_j\,\mu_{K_{j+1}}\rightharpoonup \theta h_L\,\mu_L$ weakly, and $\int_{\sphere} g_j\,d\mu_{K_{j+1}}\to\theta|\hd|\F_0$ by Proposition~\ref{p:F}(ii).
In the limit, $\theta h_L\mu_L=\theta\cF f\Hs$.
\end{proof}

\begin{lemma}[Stationary solutions]\label{l:stationary}
Let $K$ be a symmetric solution of~\eqref{f:weq} with $\F(K)=\F_0$. Then, for every $\theta\in(0,1)$, $K$ is the maximizer
of $\Phi_K$ on $\mathcal A_K$, so that the discrete flow starting from $K$ is stationary.
\end{lemma}

\begin{proof}
Let $L\in\mathcal A_K$. Since $\J(L)\ge\J(K)$, we have $\int_{\sphere}(h_L-h_K)\,d\fvm_K\ge0$, by the concavity
of $t\mapsto\J((1-t)K+tL)$ (Proposition~\ref{p:F}(vi)) and by the expression of its right derivative at $t=0$ given by
Proposition~\ref{p:F}(v). The function $\varphi(t):=\Phi_K((1-t)K+tL)$ is concave on $[0,1]$ and, since $\theta h_K>0$
and $f\,\Hs=\cF^{-1}h_K\,\fvm_K$ by~\eqref{f:weq},
\[
\varphi'(0^+)=-\frac{1-\theta}{\theta}\int_{\sphere}f\,\frac{h_L-h_K}{h_K}\,\dHs
=-\frac{1-\theta}{\theta\,\cF}\int_{\sphere}(h_L-h_K)\,d\fvm_K\le0\,.
\]
Hence $\Phi_K(L)=\varphi(1)\le\varphi(0)=\Phi_K(K)$, and the claim follows from the uniqueness of the maximizer (Lemma~\ref{l:step}).
\end{proof}

\medskip
\begin{proof}[Proof of Theorem~\ref{t:A} for torsion and eigenvalue]
Statements (i)--(iv) are proved in Lemmas~\ref{l:step}, \ref{l:discent}, \ref{l:discunif} and~\ref{t:exist}, respectively. Concerning statement (v), the `if' part follows from Lemma~\ref{l:stationary};
conversely, if $K_j=K_0$ for every $j$, then $K_0$ is a limit point of $(K_j)$,
and it is a solution by statement (iv).
\end{proof}

\medskip
\begin{proof}[Proof of Theorem~\ref{t:E}]
 Existence follows from Lemma~\ref{t:exist}, applied to any symmetric convex body $K_0$ with $\F(K_0)=\F_0$.
By the uniqueness theorem of \cite{LLS26}, there is only one origin-symmetric solution with $\F=\F_0$; by Lemma~\ref{t:exist},
every subsequence of $(K_j)$ has a further subsequence converging to it, so the whole sequence converges.
\end{proof}

\begin{remark}[Comparison with the direct method for torsion and eigenvalue]\label{r:direct}
In \cite{LU24, LLS26}, solutions of~\eqref{f:weq} for $\F\in\{\tor,\lambda_1\}$ are obtained, essentially, by the direct method of the
Calculus of Variations applied to the entropy, as in \cite{BLYZ2} for the volume: one minimizes $\E$ on $\{\J\ge\J_0\}$ among
origin-symmetric convex bodies.
The minimizer of $\E$, the origin-symmetric solution of~\eqref{f:weq} with $\F=\F_0$, and the ultimate shape of the discrete flow
starting from any symmetric convex body $K_0$ with $\F(K_0)=\F_0$ are the same body.
Indeed, by Proposition~\ref{p:C0}, every minimizing sequence satisfies $B_\delta(0)\subset L\subset B_D(0)$ for some \mbox{$0<\delta<D$},
so that a minimizer exists by the Blaschke selection theorem and Proposition~\ref{p:F}(iv),(vii).
The constraint is active, since $\E(sL)=\E(L)+\log s\,\Sint f$ for $s>0$, and the proof of Lemma~\ref{l:EL}, with $g$ replaced by $h$ and with even test functions,
shows that every minimizer is a solution of~\eqref{f:weq} with $\F=\F_0$. By Theorem~\ref{t:E}, there is only one such solution, and the discrete flow converges to it.
For capacity the situation is different, see Remark~\ref{r:dircap}.
\end{remark}

\section{Capacity: proof of Theorem~\texorpdfstring{\ref{t:A}}{1}}\label{sec:cap}

In this section $\F=\cp$ and $n\ge3$.
 The construction of the discrete flow and the proof of Theorem~\ref{t:A} follow the same lines as in Section~\ref{sec:exist}, with one essential difference:
as explained in Subsection~\ref{ss:intro-exist}, the bodies of the discrete flow might collapse onto a hyperplane, so that uniform bounds as in Lemma~\ref{l:discunif} are not available a priori.
We exclude the collapse by showing that a step of the discrete flow cannot make a body thinner than a fixed threshold, since a very thin body would carry too much cone variational measure around its thin direction.
We point out that Jerison's direct method for the non-logarithmic problem
\cite[Section~5]{Je} obtains nondegeneracy differently, from the competitor $\Omega+tB_1$ \cite[Remark~4.5 and Lemma~4.13]{Je96},
which is not admissible for the discrete flow where the obstacle is touched.

The section is organized as follows. In Subsection~\ref{ss:constrcap} we construct the discrete flow as in Subsection~\ref{ss:constr},
except that each step is now a maximization among compact convex sets, possibly with empty interior.
The next three subsections are devoted to excluding the collapse:
in Subsection~\ref{ss:thin} we prove three lemmas, which concern the geometry of thin bodies, the normals to their flat part, and a lower bound for the gradient of the equilibrium potential;
in Subsection~\ref{ss:ELineq} we prove a one-sided Euler--Lagrange inequality, which, unlike Lemma~\ref{l:EL}, holds also where the obstacle is touched;
in Subsection~\ref{ss:unifcap} we combine these results to bound from below the width of the maximizer, and we deduce uniform bounds for the bodies of the discrete flow.
Once these bounds are available, the study of the long-time behaviour in Subsection~\ref{ss:longcap}
follows the same lines as in Subsection~\ref{ss:long}, and it leads to the conclusion of the proof of Theorem~\ref{t:A}.

We fix an even, strictly positive function $f\in C(\sphere)$ and a symmetric convex body $K_0$, set $\gamma_0:=\cp(K_0)$, so that $\F_0=\gamma_0$ in~\eqref{f:zeta}, and fix a time step $\theta\in(0,1)$.

\subsection{Construction of the discrete flow}\label{ss:constrcap}

For a symmetric convex body $K$ we keep the functional $\Phi_K$ of Section~\ref{sec:exist}, which we now evaluate on compact convex sets $L$, possibly with empty interior, and we set
\[
\widetilde{\mathcal A}_K:=\Big\{L\ \text{compact convex}:\ \cp(L)\ge\gamma_0,\ (1-\theta)L\subset K\Big\}\,.
\]

\begin{lemma}[Existence and uniqueness of the maximizer]\label{l:stepcap}

Let $K$ be a symmetric convex body with $\cp(K)\ge\gamma_0$. Then $\Phi_K$ has a unique maximizer $M$ on $\widetilde{\mathcal A}_K$.
Moreover, $M$ is symmetric, $\Phi_K(M)\ge\Phi_K(K)>-\infty$, and $\cp(M)=\gamma_0$.
\end{lemma}

\begin{proof}
We follow the same lines as in the proof of Lemma~\ref{l:step}.
The class $\widetilde{\mathcal A}_K$ is closed in the Hausdorff metric by Proposition~\ref{p:C}(iv), and uniqueness follows from Proposition~\ref{p:C}(vi).
In the last step, $M_\e:=(1-\e)M$ is admissible, since $0\in M=-M$, and the integrand of $\Phi_K$ increases where $h_M>0$.
Since $M=-M$, $h_M$ vanishes exactly at the unit vectors orthogonal to the linear span of $M$, which has dimension at least $n-1$
by Proposition~\ref{p:C}(vii), because $\cp(M)\ge\gamma_0>0$. Hence $h_M>0$ outside at most two antipodal points, and $\Phi_K(M_\e)>\Phi_K(M)$.
\end{proof}

\begin{definition}[Discrete flow for capacity]\label{d:schemecap}
Given $K_0$, we define recursively $K_{j+1}$ as the maximizer of $\Phi_{K_j}$ on $\widetilde{\mathcal A}_{K_j}$.
\end{definition}

By Lemma~\ref{l:stepcap}, $K_{j+1}$ is well defined as long as $K_j$ is a convex body, and it is a symmetric compact convex set with $\cp(K_{j+1})=\gamma_0$.

The main point is to show that $K_{j+1}$ has non-empty interior, with a lower bound on the inradius uniform in $j$ (Lemma~\ref{c:schemecap}).

\subsection{Three lemmas on thin bodies}\label{ss:thin}

\begin{figure}[ht]
\centering
\includegraphics[scale=0.8]{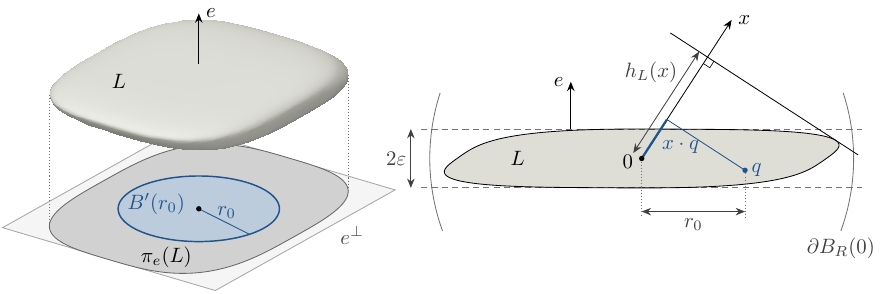}
\caption{The geometry of Lemma~\ref{l:geo}: projection of $L$ onto $e^\perp$ (left), and section of $L$ by the plane spanned by $e$ and $x$, with $q=r_0x'/|x'|+te$ (right).}
\label{fig:geo}
\end{figure}

\begin{figure}[ht]
\centering
\includegraphics[scale=0.8]{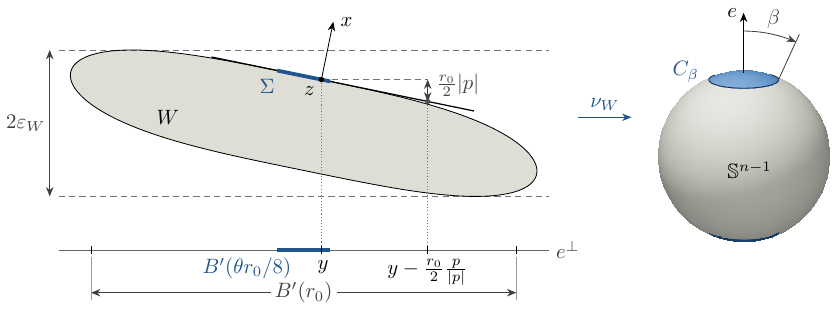}
\caption{The geometry of Lemma~\ref{l:graph}: section of $W$ by the plane spanned by $e$ and $p$ (left), and cap containing the outer normals along $\Sigma$ (right).}
\label{fig:normals}
\end{figure}

\begin{figure}[ht]
\centering
\includegraphics[scale=0.8]{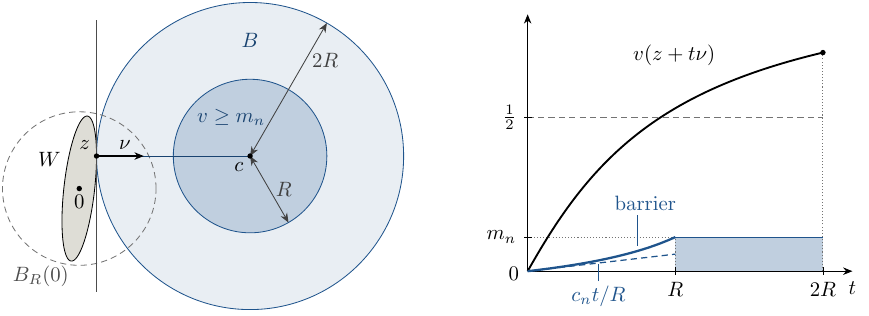}
\caption{The geometry of Lemma~\ref{l:hopf}: the ball $B=B_{2R}(c)$ touching $W$ at $z$ (left), and the function $v$ along the normal at $z$ (right).}
\label{fig:hopf}
\end{figure}

For a unit vector $e$ we write $x'=x-(x\cdot e)e$, $\pi_e$ for the orthogonal projection onto $e^\perp$, $B'(r)$ for the closed ball of radius $r$
centred at $0$ in $e^\perp$, and $\angle(x,\pm e)$ for the angle between $x\in\sphere$ and the nearest of $\pm e$.
For $\beta>0$ let $C_\beta:=\{x\in\sphere:\angle(x,\pm e)\le\beta\}$.
The three lemmas are illustrated in Figures~\ref{fig:geo}--\ref{fig:hopf}.

\begin{lemma}[Thinness in at most one direction]\label{l:geo}
Let $L$ be a symmetric compact convex set with $L\subset B_R(0)$ and $\cp(L)\ge\gamma_0$, and let $\e:=\min_{\sphere}h_L=h_L(e)$. Then:
\begin{itemize}
\item[(i)] $L\subset\{|x\cdot e|\le\e\}$;
\item[(ii)] $\pi_e(L)\supset B'(r_0)$, where $r_0>0$ depends only on $n$, $R$ and $\gamma_0$;
\item[(iii)] $h_L(x)\ge\frac{r_0}2|x'|$ for every $x\in\sphere$.
\end{itemize}
\end{lemma}

\begin{proof}
Statement (i) follows from the symmetry of $L$.

(ii) Let $\rho':=\min\{h_L(u):u\in\sphere\cap e^\perp\}$, attained at $u$. Then $\e\le\rho'$, and
$L\subset Z(\rho')$, where $Z(a):=\{|x\cdot e|\le a,\ |x\cdot u|\le a\}\cap\overline{B_R(0)}$.
Up to a rotation, $Z(a)$ does not depend on $e$ and $u$, and as $a\downarrow0$ it decreases to a compact subset of an $(n-2)$-plane.
By Proposition~\ref{p:C}(iv) and (vii) there is $r_0=r_0(n,R,\gamma_0)>0$ with $\cp(Z(r_0))<\gamma_0$; hence $\rho'>r_0$.
Since $\pi_e(L)$ is symmetric with inradius $\rho'$, it contains $B'(\rho')$.

(iii) Let $x'\ne0$. By (ii) there is $t\in[-\e,\e]$ with $r_0x'/|x'|+te\in L$, so $h_L(x)\ge r_0|x'|-\e$.
Since also $h_L(x)\ge\e$, we get $h_L(x)\ge\max\{\e,r_0|x'|-\e\}\ge r_0|x'|/2$.
\end{proof}

\begin{lemma}[Estimates on the flat part of the boundary]\label{l:graph}
Let $W$ be a symmetric convex body with $W\subset\{|x\cdot e|\le\e_W\}$ and $\pi_e(W)\supset B'(r_0)$.
Let $\Sigma\subset\partial W$ be the part of the upper boundary of $W$ lying over $B'(\theta r_0/8)$.
Then every outer unit normal $x$ of $W$ at a point of $\Sigma$ satisfies
\[
\angle(x,e)\le\frac{2\pi\e_W}{r_0}\qquad\text{and}\qquad h_W(x)\le\Big(1+\frac\theta2\Big)\e_W\,,
\]
and $\haus(\Sigma)\ge\omega_{n-1}(\theta r_0/8)^{n-1}$.
\end{lemma}

\begin{proof}
Up to a rotation, we may assume that $e=e_n$ and identify $e^\perp$ with $\R^{n-1}$.
The upper boundary of $W$ is the graph of a concave function $w$ on $\pi_e(W)\supset B'(r_0)$, with $|w|\le\e_W$.
Let $|y|\le r_0/2$, and let $p\neq0$ be a supergradient of $w$ at $y$. Since $y-\frac{r_0}{2}\frac{p}{|p|}\in B'(r_0)$, concavity gives
$-\e_W\le w\big(y-\tfrac{r_0}{2}\tfrac{p}{|p|}\big)\le w(y)-\tfrac{r_0}{2}\,|p|\le\e_W-\tfrac{r_0}{2}\,|p|$, hence $|p|\le4\e_W/r_0$.
The outer unit normals of $W$ at $z=(y,w(y))$ are the vectors $x=(-p,1)/\sqrt{1+|p|^2}$, with $p$ a supergradient of $w$ at $y$.
Hence $|x'|\le|p|$ and $\angle(x,e)=\arcsin|x'|\le\frac\pi2|x'|\le2\pi\e_W/r_0$.
Moreover, $h_W(x)=z\cdot x=(w(y)-p\cdot y)/\sqrt{1+|p|^2}$; since $h_W(x)\ge0$, for $|y|\le \theta r_0/8$ we get
$h_W(x)\le w(y)+|p|\,|y|\le\e_W+\frac{4\e_W}{r_0}\cdot\frac{\theta r_0}8=\big(1+\frac\theta2\big)\e_W$.
The area bound holds because $\Sigma$ projects onto $B'(\theta r_0/8)$ and $\pi_e$ is $1$-Lipschitz.
\end{proof}

\begin{lemma}[Lower bound for the boundary gradient]\label{l:hopf}
Let $W$ be a convex body with $0\in W\subset B_R(0)$. Then there exists a dimensional constant $c_n>0$ such that
\[
|\nabla u_W|\ge\frac{c_n}{R}\qquad\haus\text{-a.e.\ on }\partial W\,.
\]
\end{lemma}

\begin{proof}
Let $z\in\partial W$ be a point where the non-tangential limit of $\nabla u_W$ exists, and let $\nu$ be an outer normal at $z$.
Let $c:=z+2R\nu$, $B:=B_{2R}(c)$ and $v:=1-u_W\ge0$.
Since $W\subset\{(x-z)\cdot\nu\le0\}$, we have $B\subset\R^n\setminus W$, so $v$ is harmonic in $B$.
Since $W\subset B_R(0)$, $u_W\le u_{B_R(0)}=(R/|x|)^{n-2}$. Moreover $|c|^2=|z|^2+4Rh_W(\nu)+4R^2\ge4R^2$, since $h_W\ge0$.
Hence $v(c)\ge1-2^{2-n}\ge\frac12$, and by Harnack's inequality $v\ge m_n>0$ on $B_R(c)$.
Comparing $v$ with the radial harmonic function in $B\setminus B_R(c)$ that equals $m_n$ on the inner sphere and $0$ on the outer one,
we get $v(z+t\nu)\ge c_nt/R$ for small $t>0$. Hence $|\nabla u_W(z)|\ge\lim_{t\downarrow0}v(z+t\nu)/t\ge c_n/R$.
\end{proof}

\subsection{A one-sided Euler--Lagrange inequality}\label{ss:ELineq}

In Section~\ref{sec:exist}, the uniform bounds on the bodies $K_j$ are obtained from the monotonicity of the entropy (Lemma~\ref{l:discunif}),
and they imply that the obstacle is eventually not touched (see Step~4 in the proof of Lemma~\ref{t:exist}), so that the Euler--Lagrange equation obtained in Lemma~\ref{l:EL} can be successfully applied.
For capacity, the monotonicity of the entropy does not prevent the bodies from collapsing onto a hyperplane, so that the lower bound on their width has to be derived from the optimality of each step.
In writing the optimality conditions, two difficulties arise: letting $K$ and $M$ be as in Lemma~\ref{l:stepcap}, and $g=h_K-(1-\theta)h_M$,
the contact set $\{g=0\}$ may be non-empty, so that not all variations of $M$ are admissible;
moreover, $M$ may have empty interior, so that the variational formula in Proposition~\ref{p:C}(v) does not apply.
We therefore prove a one-sided inequality, obtained by enlarging $M$ through test functions $\psi$ such that $0\le\psi\le g$ and $h_M+\psi>0$.
The first condition ensures that the enlarged sets still satisfy the obstacle constraint and that the left-hand side of~\eqref{f:ELineq} is finite;
the second one ensures that they have non-empty interior.

\begin{lemma}[One-sided Euler--Lagrange inequality]\label{l:ELineq}
Let $K$ and $M$ be as in Lemma~\ref{l:stepcap}, and $g:=h_K-(1-\theta)h_M\ge0$.
Let $\psi\in C(\sphere)$ be even, with $0\le\psi\le g$ and $h_M+\psi>0$ on $\sphere$, and let $W_\delta:=B[h_M+\delta\psi]$ for $\delta\in(0,1]$.
Then, setting
\[
\kappa:=\frac{1}{(n-2)\gamma_0}\int_{\sphere}f\,\frac{h_M}{g}\,\dHs\in(0,+\infty]\,,
\]
we have
\begin{equation}\label{f:ELineq}
\int_{\sphere}f\,\frac{\psi}{g}\,\dHs\ \ge\ \kappa\,\ell_\psi\,,\qquad\ell_\psi:=\liminf_{\delta\downarrow0}\int_{\sphere}\psi\,d\fvm_{W_\delta}\,,
\end{equation}

where the right-hand side is $0$ if $\ell_\psi=0$. In particular, if $\ell_\psi>0$ then $\kappa<+\infty$.
\end{lemma}

\begin{proof}
The set $W_\delta$ is a symmetric convex body containing $M$, and $h_M\le h_{W_\delta}\le h_M+\delta\psi$ by Proposition~\ref{p:C}(viii).
In particular $\cp(W_\delta)\ge\gamma_0$ and $(1-\theta)h_{W_\delta}\le(1-\theta)h_M+g=h_K$.
Set $s:=1-(\gamma_0/\cp(W_\delta))^{1/(n-2)}\in[0,1)$, so that $(1-s)W_\delta\in\widetilde{\mathcal A}_K$.

By Proposition~\ref{p:C}(viii), $\int_{\sphere}(h_{W_\delta}-h_M)\,d\fvm_{W_\delta}=\delta\int_{\sphere}\psi\,d\fvm_{W_\delta}$.
By Proposition~\ref{p:C}(ii), $\int_{\sphere} h_{W_\delta}\,d\fvm_{W_\delta}=(n-2)\cp(W_\delta)$, and by Proposition~\ref{p:C}(vi) with $L=M$ and $\cp(M)=\gamma_0$,
\[
\delta\int_{\sphere}\psi\,d\fvm_{W_\delta}\le(n-2)\,\cp(W_\delta)^{\frac{n-3}{n-2}}\big(\cp(W_\delta)^{\frac1{n-2}}-\gamma_0^{\frac1{n-2}}\big)\,,
\]
and hence
\begin{equation}\label{f:sdelta}
\frac s\delta\ge\frac{1}{(n-2)\cp(W_\delta)}\int_{\sphere}\psi\,d\fvm_{W_\delta}\,.
\end{equation}
Moreover, $W_\delta$ decreases to $B[h_M]=M$ as $\delta\downarrow0$, so that, by Proposition~\ref{p:C}(iv),
\begin{equation}\label{f:capconv}
\lim_{\delta\downarrow0}\cp(W_\delta)=\gamma_0\,,\qquad\text{hence}\qquad\lim_{\delta\downarrow0}s=0\,.
\end{equation}

Let $a:=\psi/g\in[0,1]$ and $b:=h_M/g\in(0,+\infty]$; note that $g>0$ a.e., since $\Phi_K(M)>-\infty$.
Since $h_{W_\delta}\le h_M+\delta\psi$ and $\psi\ge0$, we have, a.e.\ on $\sphere$,
\[
h_K-(1-\theta)(1-s)h_{W_\delta}\ge g-(1-\theta)\delta\psi+(1-\theta)s\,h_M=g\,(1+X)\,,
\]
where $X:=(1-\theta)(sb-\delta a)\ge-(1-\theta)\delta$.
Taking logarithms and integrating against $f$, since $\Phi_K(M)=\int_{\sphere} f\log g$ is finite we get $\Phi_K((1-s)W_\delta)\ge\Phi_K(M)+\int_{\sphere} f\log(1+X)$.
On the other hand, $(1-s)W_\delta\in\widetilde{\mathcal A}_K$, so that $\Phi_K((1-s)W_\delta)\le\Phi_K(M)$ by the maximality of $M$. Hence
\[
0\ge\Phi_K((1-s)W_\delta)-\Phi_K(M)\ge\int_{\sphere} f\log(1+X)\,\dHs\,.
\]
Using $\log(1+X)\ge X/(1+X)$ and $1+X\ge1-(1-\theta)\delta$, and dividing by $(1-\theta)\delta$, we obtain
\[
\frac s\delta\int_{\sphere} f\,\frac{b}{1+X}\,\dHs\le\frac{1}{1-(1-\theta)\delta}\int_{\sphere} f\,a\,\dHs\,.
\]

If $\ell_\psi=0$ there is nothing to prove. Otherwise, let $\delta_k\downarrow0$ with $\int_{\sphere}\psi\,d\fvm_{W_{\delta_k}}\to\ell_\psi>0$, and let $s_k$, $X_k$
be the corresponding quantities. By~\eqref{f:sdelta} and~\eqref{f:capconv}, $\liminf_k s_k/\delta_k\ge\ell_\psi/((n-2)\gamma_0)>0$, so that the last
inequality gives
\[
\limsup_{k\to\infty}\int_{\sphere}f\,\frac{b}{1+X_k}\,\dHs\le\frac{(n-2)\gamma_0}{\ell_\psi}\int_{\sphere}f\,a\,\dHs\,.
\]
Since $s_k\to0$ by~\eqref{f:capconv} and $b<+\infty$ a.e., we have $X_k\to0$ a.e., and Fatou's lemma gives
$\int_{\sphere} fb\le\frac{(n-2)\gamma_0}{\ell_\psi}\int_{\sphere} fa$. In particular $\ell_\psi<+\infty$, because $b>0$ a.e. Since $(n-2)\gamma_0\kappa=\int_{\sphere} fb$ and $a=\psi/g$, we obtain~\eqref{f:ELineq}, and in particular $\kappa<+\infty$.
\end{proof}

\subsection{Entropy dissipation and uniform bounds}\label{ss:unifcap}

By combining Lemma~\ref{l:ELineq} with the lemmas of Subsection~\ref{ss:thin}, we now show that, along a step of the discrete flow,
the minimal width of a body cannot decrease below a fixed threshold. The uniform bounds for the bodies $K_j$ will then follow by induction (Lemma~\ref{c:schemecap}).

\begin{proposition}[Lower bound for the width]\label{p:width}
Let $K$ be a symmetric convex body with $K\subset B_R(0)$ and $\cp(K)\ge\gamma_0$, let $M$ be the maximizer of Lemma~\ref{l:stepcap},
and set $\e_K:=\min h_K$, $\e_M:=\min h_M$. Then $M$ is a convex body, and there exists $\e_*>0$, depending only on $n$, $\theta$, $\gamma_0$, $R$ and $\min f/\max f$, such that
\[
\e_M\ge\min\{\e_K,\e_*\}\,.
\]
\end{proposition}

\begin{proof}
Since $M\subset(1-\theta)^{-1}K$, we have $M\subset B_{R'}(0)$ with $R':=R/(1-\theta)$.
Let $e$ be a unit vector with $h_M(e)=\e_M$. By applying Lemma~\ref{l:geo} to $M$, we obtain that $M\subset\{|x\cdot e|\le\e_M\}$,
that its projection $\pi_e(M)$ contains the ball $B'(r_0)$, for some $r_0>0$ depending only on $n$, $R'$ and $\gamma_0$, and that $h_M(x)\ge\frac{r_0}2|x'|$ for every $x\in\sphere$.
Assume that $\e_M\le\e_K$, since otherwise there is nothing to prove.

Fix $\e'\in(0,\e_K]$ with $\e'\ge\e_M$ and $\beta:=8\e'/r_0\le\pi/4$.
Choose $\varphi\in C(\sphere)$ even, with $0\le\varphi\le1$, $\varphi=1$ on $C_\beta$ and $\operatorname{supp}\varphi\subset C_{2\beta}$,
and set $\psi:=\varphi g$. Then $\psi$ is even and continuous, and $0\le\psi\le g$.
Moreover $h_M+\psi>0$: $h_M$ can vanish only at $\pm e$, and there $\psi=g(e)\ge\e_K-(1-\theta)\e_M>0$.

We now bound from above the left-hand side of~\eqref{f:ELineq}, and from below the constant $\kappa$ and the $\liminf$ in its right-hand side.
Since $\psi/g=\varphi\in[0,1]$, we have
\begin{equation}\label{f:lhs}
\int_{\sphere}f\,\frac{\psi}{g}\,\dHs\le(\max f)\,\Hm(C_{2\beta})\le2\omega_{n-1}\,(\max f)\,\Big(\frac{16\e'}{r_0}\Big)^{n-1}\,.
\end{equation}

 On the other hand, since $g\le h_K\le R$ and $h_M\ge\frac{r_0}2|x'|$, we have
\begin{equation}\label{f:kappa0}
\kappa\ge\kappa_0:=\frac{r_0\,(\min f)}{2R(n-2)\gamma_0}\int_{\sphere}|x'|\,\dHs>0\,.
\end{equation}

 Let $W_\delta$ be as in Lemma~\ref{l:ELineq}. We claim that the quantity $\ell_\psi$ defined in~\eqref{f:ELineq} is strictly positive; more precisely, it is bounded from below by a positive constant times $\e_K$, see~\eqref{f:liminf} below.
Since $W_\delta$ contains $M$, its projection $\pi_e(W_\delta)$ contains the ball $B'(r_0)$ as well. Moreover, since $h_{W_\delta}\le h_M+\delta\psi$ and $\psi\le g\le R$,
we have $W_\delta\subset B_{2R'}(0)$ and
\[
W_\delta\subset\{|x\cdot e|\le\e_\delta\}\,,\qquad\text{with}\quad\e_\delta:=h_{W_\delta}(e)\le\e_M+\delta R\,.
\]
By Lemma~\ref{l:graph}, the outer normals of $W_\delta$ along $\Sigma$ lie in $C_{2\pi\e_\delta/r_0}\subset C_\beta$ for $\delta$ small,
so $\varphi=1$ there. For such a normal $x$, using $h_M\le h_{W_\delta}$ and $(1-\theta)(1+\theta/2)\le1-\theta/2$, we obtain
\[
g(x)\ge\e_K-(1-\theta)h_{W_\delta}(x)\ge\e_K-\Big(1-\frac\theta2\Big)(\e_M+\delta R)\ge\frac\theta2\,\e_K-\delta R\,.
\]
By Proposition~\ref{p:C}(i) and Lemmas~\ref{l:graph} and~\ref{l:hopf},
\[
\int_{\sphere}\psi\,d\fvm_{W_\delta}\ge\int_{\Sigma}(\varphi g)(\nu_{W_\delta})\,|\nabla u_{W_\delta}|^2\,d\haus
\ge\Big(\frac\theta2\,\e_K-\delta R\Big)\Big(\frac{c_n}{2R'}\Big)^2\omega_{n-1}\Big(\frac{\theta r_0}8\Big)^{n-1}\,.
\]
 Letting $\delta\downarrow0$, we obtain
\begin{equation}\label{f:liminf}
\ell_\psi=\liminf_{\delta\downarrow0}\int_{\sphere}\psi\,d\fvm_{W_\delta}\ge\frac\theta2\,\e_K\Big(\frac{c_n}{2R'}\Big)^2\omega_{n-1}\Big(\frac{\theta r_0}8\Big)^{n-1}\,.
\end{equation}

 This proves the claim, and in particular $\kappa<+\infty$ by Lemma~\ref{l:ELineq}.
Inserting~\eqref{f:lhs}, \eqref{f:kappa0} and~\eqref{f:liminf} in~\eqref{f:ELineq}, we obtain
\begin{equation}\label{f:key}
\e'^{\,n-1}\ge A\,\frac{\min f}{\max f}\,\e_K\,,\qquad
A:=\frac{\theta^n\,c_n^2\,r_0^{2n-1}\int_{\sphere}|x'|\,\dHs}{2^{3n+2}\,16^{n-1}\,R\,R'^2\,(n-2)\gamma_0}\,,
\end{equation}
for every admissible $\e'$.
If $\e_M=0$, letting $\e'\downarrow0$ in~\eqref{f:key} gives a contradiction. Hence $\e_M>0$, and $M$ is a convex body.
 We show that the statement holds with $\e_*:=\min\big\{\pi r_0/32,\,(A\min f/\max f)^{1/(n-2)}\big\}$, where $r_0=r_0(n,R',\gamma_0)$.
If $\e_M\ge\pi r_0/32$ we are done. Otherwise we can take $\e'=\e_M$, and~\eqref{f:key} gives
$\e_M^{n-1}\ge A\frac{\min f}{\max f}\e_K\ge A\frac{\min f}{\max f}\e_M$, that is, $\e_M^{n-2}\ge A\min f/\max f$.
\end{proof}

\begin{lemma}[Uniform bounds]\label{c:schemecap}
Let $(K_j)$ be the discrete flow for capacity starting from $K_0$, introduced in Definition~\ref{d:schemecap}. Then every $K_j$ is a symmetric convex body with $\cp(K_j)=\gamma_0$, and inequality~\eqref{f:discent} holds for every $j$; in particular, $\E(K_j)$ is non-increasing in $j$.
Moreover, there exist $0<\e_0<D$, depending only on $n$, $\theta$, $\gamma_0$, $f$, $\min h_{K_0}$ and $\E(K_0)$, such that
$B_{\e_0}(0)\subset K_j\subset B_D(0)$ for every $j$.
\end{lemma}

\begin{proof}
We argue by induction on $j$. If $K_j$ is a convex body, then $K_{j+1}$ is a convex body by Proposition~\ref{p:width}.
The proof of Lemma~\ref{l:discent} uses only the competitor $K_j$, so it applies and gives \eqref{f:discent}, and in particular $\E(K_{j+1})\le\E(K_j)\le\E(K_0)$.
By  Proposition~\ref{p:C0}(ii), which does not involve $\F$, $K_j\subset B_D(0)$ with $D$ depending only on $n$, $f$ and $\E(K_0)$.
Proposition~\ref{p:width} with $R=D$ then gives $\min h_{K_j}\ge\min\{\min h_{K_0},\e_*\}=:\e_0$ for every $j$.
\end{proof}

\subsection{Long-time behaviour}\label{ss:longcap}

\begin{lemma}[Limit points]\label{t:existcap}
Let $(K_j)$, $\e_0$ and $D$ be as in Lemma~\ref{c:schemecap}.
Then every subsequence of $(K_j)$ has a further subsequence converging in the Hausdorff metric to a symmetric convex body $L$
with $B_{\e_0}(0)\subset L\subset\overline{B_D(0)}$, which is a solution of~\eqref{f:weq} with $\cp(L)=\gamma_0$.
\end{lemma}

\begin{proof}
We follow the proof of Lemma~\ref{t:exist}, with  Lemma~\ref{c:schemecap} in place of Lemma~\ref{l:discunif}.
Steps 1--3 use only Lemma~\ref{l:discent}, the bounds $B_{\e_0}(0)\subset K_j\subset B_D(0)$,  Proposition~\ref{p:C0}(i), and the continuity of the
constraint along Hausdorff limits, which is Proposition~\ref{p:C}(iv) since the limits have non-empty interior.
In Step~4, Lemma~\ref{l:EL} holds for the  discrete flow for capacity with the same proof, using Proposition~\ref{p:C}(v) and~\eqref{f:wulff} in place of Proposition~\ref{p:F}(v);
Proposition~\ref{p:C}(v) applies because $B_{\e_0}(0)\subset M$.
In Step~5, by Proposition~\ref{p:C}(ii) we have the uniform bound $\fvm_{K_{j+1}}(\sphere)\le(n-2)\gamma_0/\e_0$, and we can pass to the limit by Proposition~\ref{p:C}(iv).
\end{proof}

\begin{lemma}[Stationary solutions]\label{l:stationarycap}
Let $K$ be a symmetric solution of~\eqref{f:weq} with $\cp(K)=\gamma_0$. Then, for every $\theta\in(0,1)$, $K$ is the maximizer
of $\Phi_K$ on $\widetilde{\mathcal A}_K$, so that the discrete flow starting from $K$ is stationary.
\end{lemma}

\begin{proof}
We follow the same lines as in the proof of Lemma~\ref{l:stationary}, with Lemma~\ref{l:stepcap} in place of Lemma~\ref{l:step}. The inequality
$\int_{\sphere}(h_L-h_K)\,d\fvm_K\ge0$ for $L\in\widetilde{\mathcal A}_K$ follows from Proposition~\ref{p:C}(ii),(vi), since $\cp(L)\ge\cp(K)$.
\end{proof}

\medskip
\begin{proof}[Proof of Theorem~\ref{t:A} for capacity]

Statements (i)--(iii) are proved in Lemma~\ref{c:schemecap}, and statement (iv) in Lemma~\ref{t:existcap}. Concerning statement (v), the `if' part follows from Lemma~\ref{l:stationarycap};
conversely, if $K_j=K_0$ for every $j$, then $K_0$ is a limit point of $(K_j)$, and it is a solution by statement (iv).
\end{proof}

\bigskip
\begin{remark}[$\pp$-capacity]\label{r:pcap}
For $1<\pp\le2$, Theorems~\ref{t:A} and~\ref{t:C} extend to the $\pp$-capacity $\cpp$ defined in the Introduction. The proofs are essentially the same, and we only sketch the modifications.
The statements of Proposition~\ref{p:C} remain true by \cite{CNSXYZ, CoSa}, with the natural changes in the exponents and constants. In particular, the homogeneity degree is $n-\pp$,
the Poincar\'e formula becomes $\cpp=\frac{\pp-1}{n-\pp}\int_{\sphere} h\,d\fvm$, where $\fvm$ is the $\pp$-capacitary measure, and the constant $\cF$ in~\eqref{f:weq} is modified accordingly.
The restriction $\pp\le2$ is needed in Lemma~\ref{l:geo}, since it ensures that compact subsets of $(n-2)$-planes have zero $\pp$-capacity (see \cite[Lemma~2.3]{XX22} for $\pp<2$).
Lemma~\ref{l:hopf} and Proposition~\ref{p:width} hold with constants depending also on $\pp$ (see \cite[Lemma~2.18]{CNSXYZ} for the former).
Finally, for $\pp<2$ the regularity of the solutions follows from \cite[Theorem~1.4]{CNSXYZ}. For $1<\pp<2$, an existence result for the even logarithmic Minkowski problem, obtained by a variational method, is stated in \cite[Theorem~1.1]{Ji20}.
\end{remark}

\section{Capacity: proofs of Theorems~\texorpdfstring{{\ref{t:D}} and~\ref{t:nonuniq}}{3 and 4}}\label{sec:nonuniq}

In this section $n\ge3$ and $\F=\cp$.

\subsection{Failure of the logarithmic Brunn--Minkowski inequality: proof of Theorem~\texorpdfstring{\ref{t:D}}{3}}

Inequality~\eqref{f:logBM} holds for torsion and eigenvalue \cite{LLS26}, but not for capacity.  The following result proves Theorem~\ref{t:D}.

\begin{proposition}[Counterexample to the logarithmic Brunn--Minkowski inequality]\label{p:nologBM}
Let $n\ge3$, let $B$ be the closed unit ball and $K_\delta:=B\cap\{|x_n|\le\delta\}$. Then, for $\delta>0$ small enough,
\[
\cp\big(\tfrac12\cdot K_\delta+_0\tfrac12\cdot B\big)<\cp(K_\delta)^{1/2}\,\cp(B)^{1/2}\,.
\]
\end{proposition}

\begin{proof}
Let $g:=h_{K_\delta}^{1/2}h_B^{1/2}$. Since $h_{K_\delta}\le1$ and $h_{K_\delta}(\pm e_n)=\delta$, we have $g\le1$ and $g(\pm e_n)=\sqrt\delta$,
hence $M_\delta:=\tfrac12\cdot K_\delta+_0\tfrac12\cdot B=B[g]\subset K_{\sqrt\delta}$. If the claim were false for a sequence $\delta_j\to0$, then by monotonicity
\[
\cp(K_{\sqrt{\delta_j}})\ge\cp(M_{\delta_j})\ge\cp(K_{\delta_j})^{1/2}\cp(B)^{1/2}\,.
\]
As $\delta\downarrow0$, $K_\delta$ decreases to the $(n-1)$-dimensional disc $D:=B\cap\{x_n=0\}$, so by Proposition~\ref{p:C}(iv) we get $\cp(D)\ge\cp(D)^{1/2}\cp(B)^{1/2}$.
Since $\cp(D)>0$, this gives $\cp(D)\ge\cp(B)$, and hence $\cp(D)=\cp(B)$ by monotonicity. Since the infimum in the definition of capacity is attained, in the energy space, only by the equilibrium potential,
$B$ and $D$ would then have the same equilibrium potential. This is impossible, since the equilibrium potential of $D$ is strictly less than $1$ outside $D$.
\end{proof}

\begin{remark}[Differential form of the inequality]\label{r:nologBM}
For capacity, the logarithmic Minkowski inequality
\begin{equation}\label{f:logMink}
\frac{1}{(n-2)\cp(K)}\int_{\sphere}\log\frac{h_L}{h_K}\,h_K\,d\fvm_K\ \ge\ \log\frac{\J(L)}{\J(K)}
\end{equation}
fails as well for some pair of symmetric convex bodies $K,L$. Indeed, if it held for all such pairs, then~\eqref{f:logBM} would hold, by the same argument as for volume \cite{BLYZ} (see also \cite{BRF24}), in contradiction with Proposition~\ref{p:nologBM}.
\end{remark}

\subsection{Non-uniqueness: proof of Theorem~\texorpdfstring{{\ref{t:nonuniq}}}{4}}

The idea of the proof is the following. Let $\mathcal G$ be the group of linear isometries of $\R^n$ generated by the permutations of the coordinates and by
the reflections $x_i\mapsto-x_i$, i.e.\ the symmetry group of the cube. We look for a $\mathcal G$-invariant weight such that a body which is flat in one coordinate direction has lower entropy than
every $\mathcal G$-invariant body with the same capacity. In this way, the discrete flows starting from the flat body and from a cube with the same capacity will have different limit points.

For $a>0$ and $w\ge0$ we set
\[
C_a:=[-a,a]^n\,,\qquad Q_w:=[-1,1]^{n-1}\times[-\sqrt w,\sqrt w]\,,
\]
and we define $\gamma_w$ and $a_w>0$ by
\[
\gamma_w:=\cp(Q_w)=\cp(C_{a_w})\,.
\]
Notice that $Q_0=[-1,1]^{n-1}\times\{0\}$ has positive capacity by Proposition~\ref{p:C}(vii), so that $a_0$ is well defined, and it depends only on $n$.
Since $Q_0\subset Q_w$, by monotonicity we have $a_w\ge a_0$, a lower bound which is uniform in $w$.
This is the point where the argument is specific to capacity: volume, torsion and $\lambda_1^{-1}$ tend to $0$ on $Q_w$ as $w\downarrow0$, so that for these functionals
we would have $a_0=0$. This is consistent with the uniqueness result in \cite{LLS26} for torsion and eigenvalue.

\begin{figure}[ht]
\centering
\includegraphics[scale=0.8]{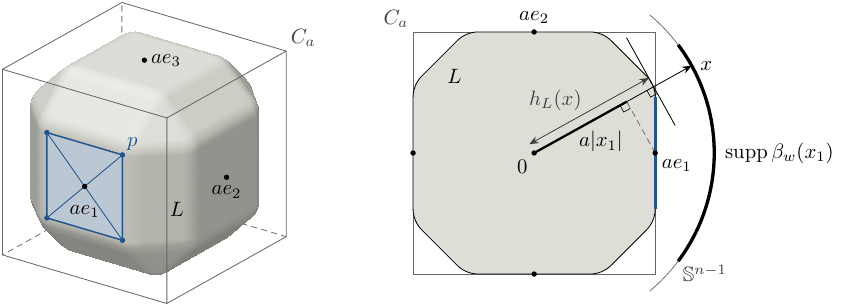}
\caption{The geometry of Lemma~\ref{l:Ginv}: the body $L$ inside the cube $C_a$, with the contact square on one face (left), and the section of $L$ by the plane spanned by $e_1$ and $e_2$ (right).}
\label{fig:ginv}
\end{figure}

We now choose the weight.
For $w\in(0,\frac14)$ let $\beta_w\in C^\infty([-1,1])$ be even and non-negative, with support in $\{|t|\ge1-w\}$ and
$\int_{\sphere}\beta_w(x_1)\,\dHs(x)=1$, and set
\[
f_w(x):=1+\sum_{i=1}^n\beta_w(x_i)\,,\qquad x\in\sphere\,.
\]
Then $f_w$ is smooth, even, strictly positive and $\mathcal G$-invariant. The supports of the functions $\beta_w(x_i)$ are pairwise disjoint,
since $|x_i|,|x_j|\ge1-w$ is impossible for $i\neq j$.  Note that $f_w$ is far from constant: its maximum is  at least of order $w^{-(n-1)/2}$.
We denote by $\E_w$ the corresponding entropy, namely
\[
\E_w(L):=\Sint f_w\log h_L\,.
\]
The purpose of the next two lemmas is to bound the entropy $\E_w$ from below on $\mathcal G$-invariant bodies, uniformly in $w$, and from above on the flat body $Q_w$.
The first one is illustrated in Figure~\ref{fig:ginv}.

\begin{lemma}[Lower bound on $\mathcal G$-invariant bodies]\label{l:Ginv}
Let $L$ be a $\mathcal G$-invariant convex body with $\cp(L)\ge\gamma_w$. Then
\[
|\sphere|\,\E_w(L)\ \ge\ |\sphere|\log\frac{a_0}{\sqrt n}+n\log\big((1-w)\,a_0\big)\,.
\]
\end{lemma}

\begin{proof}
Let $a:=h_L(e_1)$ and let $p\in L$ with $p_1=a$. The average of the $2^{n-1}$ points obtained from $p$ by changing the signs of $p_2,\dots,p_n$
is $ae_1$, which belongs to $L$ by convexity. By $\mathcal G$-invariance, $\pm ae_i\in L$ and $h_L(\pm e_i)=a$ for every $i$. Hence $L\subset C_a$,
so $\cp(C_a)\ge\gamma_w$ and $a\ge a_w\ge a_0$; moreover $h_L(x)\ge a\max_i|x_i|\ge a/\sqrt n$ on $\sphere$, and $h_L(x)\ge a|x_i|\ge a(1-w)$ on the support of $\beta_w(x_i)$.
Therefore
\begin{align*}
|\sphere|\,\E_w(L)&=\int_{\sphere}\log h_L\,\dHs+\sum_{i=1}^n\int_{\sphere}\beta_w(x_i)\log h_L\,\dHs\\
&\ge|\sphere|\log\frac{a}{\sqrt n}+n\log\big(a(1-w)\big)\,,
\end{align*}
and the claim follows from $a\ge a_0$.
\end{proof}

\begin{lemma}[Upper bound on the flat body]\label{l:flat}
For every $w\in(0,\frac14)$ we have
\[
|\sphere|\,\E_w(Q_w)\le(|\sphere|+n-1)\log\sqrt n+\log\big(2n\sqrt w\big)\,.
\]
\end{lemma}

\begin{proof}
Since $Q_w\subset C_1$, we have $h_{Q_w}\le h_{C_1}\le\sqrt n$ on $\sphere$. On the support of $\beta_w(x_n)$ we have $|x_n|\ge1-w$, hence
$|x_i|\le\sqrt{1-x_n^2}\le\sqrt{2w}$ for $i<n$, so that $h_{Q_w}(x)=\sum_{i<n}|x_i|+\sqrt w\,|x_n|\le2n\sqrt w$.
The claim follows by inserting these bounds in $|\sphere|\,\E_w(Q_w)=\int_{\sphere}\log h_{Q_w}+\sum_i\int_{\sphere}\beta_w(x_i)\log h_{Q_w}$.
\end{proof}

By combining Lemmas~\ref{l:Ginv} and~\ref{l:flat}, we obtain the entropy gap needed in the proof of Theorem~\ref{t:nonuniq}.

\begin{corollary}[Entropy gap]\label{c:gap}
There is $w_n\in(0,\frac14)$, depending only on $n$, such that for $w\le w_n$
\[
\E_w(Q_w)<\inf\big\{\E_w(L):\ L\ \text{a $\mathcal G$-invariant convex body with }\cp(L)\ge\gamma_w\big\}\,.
\]
\end{corollary}

\begin{proof}

Let $L$ be a $\mathcal G$-invariant convex body with $\cp(L)\ge\gamma_w$. Since $1-w\ge\frac34$, by Lemmas~\ref{l:Ginv} and~\ref{l:flat} there is a constant $C(n)$, depending only on $n$, such that
\[
|\sphere|\,\big(\E_w(Q_w)-\E_w(L)\big)\le C(n)+\frac12\log w\,.
\]
The right-hand side tends to $-\infty$ as $w\downarrow0$. Hence it is negative, say smaller than $-1$, for $w\le w_n$,
and the claim follows.
\end{proof}

\begin{proof}[Proof of Theorem~\ref{t:nonuniq}]
Fix $w\in(0,w_n]$, with $w_n$ as in Corollary~\ref{c:gap}. We prove the statement for the weight $f_w$. By homogeneity, it suffices to consider solutions with capacity $\gamma_w$: if $L$ is a solution of~\eqref{f:weq}
with $\cp(L)=\gamma_w$, then $sL$ is a solution with $\cp(sL)=s^{n-2}\gamma_w$, since both sides of the equation are homogeneous of degree $n-2$.
Moreover, a dilation by $s$ changes the entropy of all solutions by the same constant, so that it preserves the strict inequalities between their entropies.
Finally, if $(K_j)$ is the discrete flow starting from $K_0$, then $(sK_j)$ is the discrete flow starting from $sK_0$, with the same time step.

We shall use the following consequences of the $\mathcal G$-invariance of $f_w$, $\Hs$ and $\cp$. If $L$ is a solution and $\tau\in\mathcal G$, then $\tau L$ is also a solution, with the same capacity,
since $h_{\tau L}=h_L\circ\tau^{-1}$ and $\fvm_{\tau L}=\tau_\#\fvm_L$. Moreover, if the initial body of the discrete flow (Definition~\ref{d:schemecap}) is invariant under a subgroup of $\mathcal G$,
then so is every $K_j$, by the uniqueness of the maximizer in Lemma~\ref{l:stepcap}, and hence so is every limit point.

(i) Let us first take as initial body the cube $C_{a_w}$, which is $\mathcal G$-invariant and has capacity $\gamma_w$. By Lemma~\ref{t:existcap}, we obtain a $\mathcal G$-invariant solution $L_0$ with $\cp(L_0)=\gamma_w$.

Let us now take as initial body $Q_w$. By Lemmas~\ref{c:schemecap} and~\ref{t:existcap}, $\E_w(K_j)\le\E_w(Q_w)$ and $h_{K_j}\ge\e_0$ for every $j$, and a subsequence converges to a solution $L$ with $\cp(L)=\gamma_w$.
Since $h_{K_j}\to h_L$ uniformly along this subsequence, we have $\E_w(L)\le\E_w(Q_w)$, so that $L$ is not $\mathcal G$-invariant by Corollary~\ref{c:gap}.
On the other hand, $L$ is invariant, as $Q_w$, under the subgroup $H$ of $\mathcal G$ generated by the reflections and by the permutations of the first $n-1$ coordinates.

For $i=1,\dots,n$ let $\tau_i\in\mathcal G$ be the exchange of $x_i$ and $x_n$, so that $\tau_n$ is the identity. The bodies $\tau_iL$ are solutions with capacity $\gamma_w$, and they differ from $L_0$, since they are not $\mathcal G$-invariant.
Moreover, they are pairwise distinct: if $\tau_iL=\tau_jL$ for some $i\neq j$, then $L$ would be invariant under $\tau_j\tau_i$, which together with $H$ generates $\mathcal G$. Hence $L$ would be $\mathcal G$-invariant, a contradiction. Therefore $L_0,\tau_1L,\dots,\tau_nL$ are $n+1$ distinct solutions, which are smooth by Theorem~\ref{t:C}.
They all have the same cone capacitary measure $\cF f_w\,\Hs$, but not the same entropy, since $\E_w(\tau_iL)=\E_w(L)<\E_w(L_0)$ for $i=1,\dots,n$, by Corollary~\ref{c:gap}.

For $n=3$, the bodies $L_0$, $L$ and $\tau L$, with $\tau:=\tau_1$, are depicted qualitatively in Figure~\ref{fig:nonuniq}.

(ii) Let $C:=C_{a_w}$ and $Q:=Q_w$, and let $\theta\in(0,1)$. As observed above, every limit point of the discrete flow starting from $C$ is $\mathcal G$-invariant. On the other hand, by the argument used for $L$ in the proof of (i), every limit point $M$ of the discrete flow starting from $Q$ satisfies $\E_w(M)\le\E_w(Q_w)$, so that it is not $\mathcal G$-invariant by Corollary~\ref{c:gap}. This proves (ii).
\end{proof}

\begin{remark}[Comparison with the direct method for capacity]\label{r:dircap}
As observed in \cite[Section~5]{LU24}, in the case of capacity minimizing sequences of $\E$ on $\{\cp\ge\gamma_0\}$ might collapse onto a hyperplane. For $f$ continuous and strictly positive, however, the entropy attains its minimum among symmetric convex bodies.
Indeed, by Propositions~\ref{p:C0}(ii) and~\ref{p:C}(iv), and by Lemma~\ref{l:geo}(iii), which allows us to pass to the limit in the entropy along a minimizing sequence, $\E$ has a minimizer $M$ among symmetric compact convex sets with $\cp\ge\gamma_0$, possibly with empty interior, and $\cp(M)=\gamma_0$ by scaling. Assume that $M\subset e^\perp$ for some unit vector $e$, and for $t>0$ small let $W_t$ be the convex hull of $M\cup\big(\frac12M+[-te,te]\big)$, so that $h_{W_t}=\max\{h_M,\frac12h_M+t|x\cdot e|\}$.
Since $M$ contains a ball of $e^\perp$ centred at the origin, we have $h_M(x)\ge c\,|x'|$, with $x':=x-(x\cdot e)e$. Hence $h_{W_t}-h_M$, which is at most $t$, vanishes outside two caps of radius $Ct$ around $\pm e$, and
\[
\E(W_t)\le\E(M)+C\int_0^{Ct}\eta^{n-2}\log\Big(1+\frac{Ct}\eta\Big)\,d\eta\le\E(M)+C\,t^{n-1}\,.
\]
On the other hand, $W_t$ has a face with outer normal $e$, contained in $\{x\cdot e=t\}$ and with area at least $c$, so that $\int_{\sphere}(h_{W_t}-h_M)\,d\fvm_{W_t}\ge ct$ by Lemma~\ref{l:hopf}, and $\cp(W_t)\ge\gamma_0+ct$ by Proposition~\ref{p:C}(ii),(vi).
Therefore the dilate of $W_t$ with capacity $\gamma_0$ has entropy at most $\E(M)+Ct^{n-1}-ct$, which is smaller than $\E(M)$ for $t$ small, since $n\ge3$. This contradiction shows that $M$ is a convex body, and, as in Remark~\ref{r:direct}, $M$ is a solution of~\eqref{f:weq}.
In contrast with the case of torsion and eigenvalue, however, there may be ultimate shapes which do not minimize $\E$, as shown by Theorem~\ref{t:nonuniq}.
\end{remark}

\begin{remark}[$\pp$-capacity]\label{r:pcapnonuniq}
As in the case of Theorems~\ref{t:A} and~\ref{t:C}, discussed in Remark~\ref{r:pcap}, Theorems~\ref{t:D} and~\ref{t:nonuniq} extend to the $\pp$-capacity $\cpp$ with essentially the same proofs.
Theorem~\ref{t:D} holds for every $1<\pp<n$. Indeed, the proof of Proposition~\ref{p:nologBM} relies only on the monotonicity of the capacity, on its continuity along decreasing sequences,
and on the inequalities $0<\cp(D)<\cp(B)$. The first two properties remain true for $\cpp$ by \cite{CNSXYZ}; moreover, $\cpp(D)>0$ since $\pp>1$, and $\cpp(D)<\cpp(B)$ by the same argument as for $\cp$.
Theorem~\ref{t:nonuniq} holds for $1<\pp\le2$, since in this range we can use the discrete flow for $\cpp$. In the proof, the homogeneity degree becomes $n-\pp$,
and the constants $a_0$ and $w_n$ depend also on $\pp$.
\end{remark}

\section{Regularity: proofs of Theorems~\texorpdfstring{\ref{t:B} and~\ref{t:C}}{5 and 6}}\label{sec:reg}

\subsection{Outline of the method}\label{ss:outline}

Let $V\subset\R^n$ be a bounded convex domain as in Theorem~\ref{t:B}, namely such that $\fvm_V=g\,\Hs$, with $g$ bounded between two positive constants,
and let $u$ be its torsion function, if $\F=\tor$, or its first eigenfunction, if $\F=\lambda_1$.
We follow the strategy described in Subsection~\ref{ss:intro-reg}: locally, $\partial V$ is the graph of a convex function $\phi$, which solves a Monge--Amp\`ere equation with right-hand side comparable to $|\nabla u|^2$ (see Lemma~\ref{l:MAgraph} and \cite[Proposition~7.5]{Je96}), and the main step is the doubling property of $|\nabla u|^2\,d\haus$ on slices (see Proposition~\ref{t:doubling}).
The scheme is that of Jerison's regularity theory for the capacitary Minkowski problem \cite[Sections~6--7]{Je96}, which in turn relies on Caffarelli's regularity theory for the Monge--Amp\`ere equation \cite{Caf90b, Caf90a, Caf91}.

The section is organized as follows.
\begin{itemize}[leftmargin=1.2em]
\item[--] In Subsection~\ref{ss:est} we collect some interior estimates for $u$, we prove an inequality between the values of $u$ at points which correspond to each other under a homothety (Lemma~\ref{l:homot}), and we compare the averages of $|\nabla u|$ on boundary balls with the values of $u$ at interior points (Lemma~\ref{l:63}), by means of Dahlberg's estimates.
\item[--] In Subsection~\ref{ss:doubling} we prove the doubling property on slices, following the argument used by Jerison for the harmonic measure in \cite[Section~5]{Je91}.
\item[--] In Subsection~\ref{ss:C1beta} we derive the Monge--Amp\`ere equation for $\phi$, and we obtain
strict convexity, $C^{1,\beta}$ regularity and the lower bound for $|\nabla u|$.
\item[--] In Subsection~\ref{ss:higher} we obtain higher regularity, by Caffarelli's $C^{2,\gamma}$ estimates and a bootstrap, and we conclude the proofs of Theorems~\ref{t:B} and~\ref{t:C}. For capacity, the latter is a direct consequence of Jerison's regularity theorem \cite[Theorem~0.8]{Je96}.
\end{itemize}

Except for the proof of Theorem~\ref{t:C} for capacity, we assume $n\ge2$ and $\F\in\{\tor,\lambda_1\}$. From now on, $V$ is an arbitrary bounded convex domain with
\[
B_{r_0}(0)\subset V\subset B_{R_0}(0)\,,
\]
and no assumption on $\fvm_V$ is made until Subsection~\ref{ss:C1beta}. As above, $u$ is the torsion function or the first eigenfunction of $V$:
it is positive in $V$, vanishes on $\partial V$, and satisfies $-\Delta u=1$ if $\F=\tor$, and $-\Delta u=\lambda_1(V)\,u$ if $\F=\lambda_1$. In particular, $u$ is superharmonic.

In this section $c$ and $C$ denote positive constants, which may change from line to line and which, unless otherwise stated, depend only on $n$ and $R_0/r_0$.
The radii $\rho_0,r_1$ below are of the form $c\,r_0$. We shall repeatedly use that
$V$ is a Lipschitz domain, whose Lipschitz character depends only on $R_0/r_0$, and that $\lambda_1(V)\le\lambda_1(B_{r_0})\le C/r_0^2$.

\subsection{Interior and boundary estimates}\label{ss:est}

We start with two elementary interior estimates, which follow from Harnack's inequality.

\begin{lemma}[Harnack estimates]\label{l:posit}
Let $V$ be as above, and let $u$ be its torsion function or its first eigenfunction. Then the following properties hold.
\begin{itemize}
\item[(i)] If $B_{2\rho}(y)\subset V$, then $\sup_{B_\rho(y)}u\le C\inf_{B_\rho(y)}u$.
\item[(ii)] If $\dist(y,\partial V),\dist(y',\partial V)\ge\rho$ and $|y-y'|\le \tau\rho$, then $u(y)\le C(\tau)\,u(y')$.
\end{itemize}
\end{lemma}

\begin{proof}
(i) For torsion, $q:=u+|x-y|^2/(2n)$ is harmonic and non-negative in $B_{2\rho}(y)$, so $u(x)\le Cu(x')+C\rho^2$ for $x,x'\in B_\rho(y)$;
moreover $u\ge\frac3{2n}\rho^2$ on $B_\rho(y)$ by comparison with the torsion function of $B_{2\rho}(y)$.
For the eigenfunction, $\Delta u+\lambda_1u=0$ with $\lambda_1\rho^2\le\lambda_1R_0^2\le C$, and Harnack's inequality for this equation applies.

(ii) $\dist(\cdot,\partial V)$ is concave on $V$, so the segment $[y,y']$ stays at distance at least $\rho$ from $\partial V$.
It is covered by $C(\tau)$ balls of radius $\rho/2$, and we apply (i) to each of them.
\end{proof}

We now come to the main tool of this subsection, namely an inequality between the values of $u$ at points which correspond to each other under a homothety. For the Green function of a convex domain, an inequality of this kind is due to Jerison \cite[Lemma~D]{Je91}.

\begin{lemma}[Homotheties]\label{l:homot}
Let $\F\in\{\tor,\lambda_1\}$ and $s_0\in(0,1]$. There is $c>0$, depending only on $n$, $R_0/r_0$ and $s_0$, such that
\begin{equation}\label{f:homot}
u\big(x_0+s(x-x_0)\big)\ge c\,u(x)\qquad\text{for every }x_0\in\overline V\,,\ s\in[s_0,1]\,,\ x\in V\,.
\end{equation}
\end{lemma}

\begin{proof}
The function $u^q$ is concave in $V$ for a suitable $q>0$: for torsion we can take $q=\frac12$ \cite[Theorem~4.1]{Ken85}, and for the eigenfunction $q=c/(\lambda_1(V)\diam(V)^2)$, with an explicit constant $c>0$ \cite{LT26}.
In both cases $q\ge c$, because $\lambda_1(V)\diam(V)^2\le C$. Since $u^q$ is continuous on $\overline V$ and non-negative, we have
\[
u\big(x_0+s(x-x_0)\big)^q\ge(1-s)\,u(x_0)^q+s\,u(x)^q\ge s\,u(x)^q\,,
\]
so that~\eqref{f:homot} holds with $c=s_0^{1/q}$.
\end{proof}

By combining Lemma~\ref{l:homot} with Dahlberg's estimates for harmonic functions, we can now compare the values of $u$ at interior points with the averages of $|\nabla u|$ on the boundary balls
\begin{equation}\label{f:bball}
\Delta_\rho(x_0):=B_\rho(x_0)\cap\partial V\,,\qquad x_0\in\partial V\,,\ \rho>0\,.
\end{equation}
Recall that $B_{r_0}(0)\subset V$, so that $|x_0|\ge r_0$ for every $x_0\in\partial V$.

\begin{lemma}[Comparability on boundary balls]\label{l:63}
Let $\F\in\{\tor,\lambda_1\}$. There exists $\rho_0\in(0,r_0)$ such that, for every $x_0\in\partial V$ and $0<\rho\le\rho_0$, if $x_\rho$ denotes the point of the segment $[0,x_0]$ at distance $\rho$ from $x_0$, we have
\[
\Big(\,\dashint_{\Delta_\rho(x_0)}|\nabla u|^2\,d\haus\Big)^{1/2}\le C\,\frac{u(x_\rho)}{\rho}\,,\qquad
\dashint_{\Delta_\rho(x_0)}|\nabla u|\,d\haus\ge c\,\frac{u(x_\rho)}{\rho}\,.
\]
\end{lemma}

\begin{proof}
Since $V$ contains the convex hull of $x_0$ and $B_{r_0}(0)$, we have $\dist(x_\rho,\partial V)\ge\rho\,r_0/R_0$.
Fix a large constant $\tau$, depending on the Lipschitz character of $V$, and let $\mathcal D:=V\cap B_{\tau\rho}(x_0)$, with $\rho\le\rho_0:=c\,r_0$.
We have $u\le C\,u(x_\rho)$ in $\mathcal D$. Indeed, for $x\in\mathcal D$ let $y:=\frac12(x_\rho+x)$: we have $u(x)\le C\,u(y)$ by Lemma~\ref{l:homot}, and $u(y)\le C\,u(x_\rho)$ by Lemma~\ref{l:posit}(ii),
since $\dist(y,\partial V)\ge\frac12\dist(x_\rho,\partial V)$ and $|y-x_\rho|\le C\rho$. We claim that
\begin{equation}\label{f:rhs}
0<-\Delta u\le C\,\frac{u(x_\rho)}{\rho^2}\qquad\text{in }\mathcal D\,.
\end{equation}
For the eigenfunction this holds because $\lambda_1(V)\rho^2\le C$. For torsion we have $u(x_\rho)\ge c\rho^2$, by comparison with the torsion function of a ball of centre $x_\rho$ and radius $\rho\,r_0/R_0$.

\emph{Upper bound.} Let $v$ be the harmonic function in $\mathcal D$ with $v=u$ on $\partial\mathcal D$, and let $w$ be the torsion function of $\mathcal D$. By~\eqref{f:rhs} and the maximum principle
\[
0\le v\le u\le v+C\,\frac{u(x_\rho)}{\rho^2}\,w\qquad\text{in }\mathcal D\,.
\]
All these functions vanish on $\Delta_{\tau\rho}(x_0)$. Since $|\nabla u(y)|=\lim_{t\downarrow0}u(y-t\nu)/t$ at $\haus$-a.e.\ $y\in\partial V$, where $\nu$ is the outer normal, and similarly for $v$ and $w$, we have
$|\nabla u|\le|\nabla v|+Cu(x_\rho)\rho^{-2}|\nabla w|$ a.e.\ on $\Delta_{\tau\rho}(x_0)$. By Proposition~\ref{p:F}(i) $|\nabla w|\le\frac12\diam\mathcal D\le \tau\rho$, and by Dahlberg's estimates \cite{Dahl, JK82}, in the form of \cite[Theorem~4.7]{Je96},
\[
\Big(\,\dashint_{\Delta_\rho(x_0)}|\nabla v|^2\,d\haus\Big)^{1/2}\le C\,\frac{v(x_\rho)}\rho\le C\,\frac{u(x_\rho)}\rho\,.
\]

\emph{Lower bound.} Let $B$ be the ball of centre $x_\rho$ and radius $\rho\,r_0/(2R_0)$, and let $v_0$ be the harmonic function in
$\mathcal D\setminus\overline B$ which equals $1$ on $\partial B$ and $0$ on $\partial\mathcal D$. By Lemma~\ref{l:posit}(i) we have $u\ge c\,u(x_\rho)$ on $\partial B$. Since $u$ is positive and superharmonic, the maximum principle gives
$u\ge c\,u(x_\rho)\,v_0$ in $\mathcal D\setminus B$, and hence $|\nabla u|\ge c\,u(x_\rho)\,|\nabla v_0|$ a.e.\ on $\Delta_\rho(x_0)$. The claim follows by applying \cite[Theorem~4.7]{Je96} to $v_0$ at scale $c\rho$. Indeed, by comparison with the radial harmonic function in the annulus with centre $x_\rho$ and radii $\rho\,r_0/(2R_0)$ and $\rho\,r_0/R_0$, we have $v_0\ge c$ at distance $\frac34\rho\,r_0/R_0$ from $x_\rho$, and hence $v_0\ge c$ at height $c\rho$ above $x_0$ by Harnack's inequality.
\end{proof}

\subsection{\texorpdfstring{The doubling property}{The doubling property}}\label{ss:doubling}

We now prove that the measure $|\nabla u|^2\,d\haus$ is doubling on the slices of $\partial V$. We follow the argument of \cite[Section~5]{Je91}, with Lemma~\ref{l:homot} in place of \cite[Lemma~D]{Je91}, and we work in local charts, which we now introduce.

Given $x_0\in\partial V$, we set $e:=-x_0/|x_0|$, and we denote by $(y',y_n)$ the point $x_0+y'+y_ne$, with $y'\in e^\perp\cong\R^{n-1}$ and $y_n\in\R$; in particular, $x_0=(0',0)$ and $0=(0',|x_0|)$.
Since $V$ contains the convex hull of $x_0$ and $B_{r_0}(0)$, near $x_0$ its boundary is the graph of a convex function $\phi$, with $\phi(0')=0$ and Lipschitz constant at most $M:=3R_0/r_0$. More precisely, denoting by $B'_r$ the ball of $\R^{n-1}$ with centre $0'$ and radius $r$, and
setting $r_1:=\min\{\rho_0,\,r_0/(32M)\}$, with $\rho_0$ as in Lemma~\ref{l:63}, we have
\begin{equation}\label{f:chart}
V\cap\big(B'_{2r_1}\times(-\tfrac{r_0}4,\tfrac{r_0}4)\big)=\big\{(y',y_n):\ y'\in B'_{2r_1}\,,\ \phi(y')<y_n<\tfrac{r_0}4\big\}\,.
\end{equation}
We refer to this representation as the chart at $x_0$, and we set $X(y'):=(y',\phi(y'))\in\partial V$ for $y'\in B'_{2r_1}$. We call \emph{section of $\phi$} any non-empty set of the form
\[
S=\{y'\in B'_{r_1}:\ \phi(y')<\ell(y')\}\,,\qquad\ell\ \text{affine}\,,\quad\overline S\subset B'_{r_1}\,,
\]
and \emph{slice of $\partial V$} the corresponding set $X(S)$. We denote by $\frac12S$ the image of $S$ under the homothety of ratio $\frac12$ centred at the centroid $b_S$ of $S$.

\begin{proposition}[Doubling on slices]\label{t:doubling}
Let $u$ be the torsion function or the first eigenfunction of $V$. There is $C$ such that, in every chart and for
every section $S$,
\[
\int_{X(S)}|\nabla u|^2\,d\haus\le C\int_{X(\frac12S)}|\nabla u|^2\,d\haus\,.
\]
\end{proposition}

\begin{proof}
Let $S=\{\phi<\ell\}$ be a section, let $a\le r_1$ be its inradius, and set $S_0:=S-b_S$. Since $\phi=\ell$ on $\partial S$ and $\phi$ is $M$-Lipschitz, we have $|\nabla\ell|\le M$ and
\begin{equation}\label{f:gap}
0<\ell-\phi\le2M\dist(\cdot,\partial S)\le2Ma\qquad\text{in }S\,.
\end{equation}
For $y'\in S$ let $z(y'):=(y',\ell(y')+a)$. By~\eqref{f:gap} and~\eqref{f:chart}, both $\dist(z(y'),\partial V)$ and $|z(y')-X(y')|$ are comparable to $a$.

\emph{Step 1.} We claim that
\begin{equation}\label{f:Lambda}
u(z(y'_1))\le C\,u(z(y'_0))\qquad\text{for every }y'_1\in S\,,\ y'_0\in\tfrac12S\,.
\end{equation}
By John's lemma, in the form of \cite[Theorem~2.4]{GH03}, there is an ellipsoid $E$ centred at the origin such that $\e_nE\subset S_0\subset E$, where $\e_n\in(0,1)$ depends only on $n$. In particular, $-S_0\subset E\subset\e_n^{-1}S_0$.
Hence, if $s\in(0,1)$ is small enough, depending only on $n$, we have
\[
y'_2:=\frac{y'_0-s\,y'_1}{1-s}\in b_S+\frac{\frac12+s\,\e_n^{-1}}{1-s}\,S_0{}\subset S\,.
\]
Since $\ell$ is affine and $y'_0=y'_2+s(y'_1-y'_2)$, the homothety with centre $z(y'_2)\in V$ and ratio $s$ maps $z(y'_1)$ to $z(y'_0)$, and~\eqref{f:Lambda} follows from Lemma~\ref{l:homot}.

\emph{Step 2.} Let $\Lambda:=u(z(b_S))/a$ and $\frac{\e_na}4\le\rho\le a$. By~\eqref{f:Lambda}, $u(z(y'))\le C\,a\Lambda$ for $y'\in S$, and $u(z(y'))\ge c\,a\Lambda$ for $y'\in\frac12S$.
Since $a\le r_1\le\rho_0$, we can apply Lemma~\ref{l:63} at $x_0:=X(y')$, and $u(x_\rho)$ is comparable to $u(z(y'))$ by Lemma~\ref{l:posit}(ii). Therefore, by Jensen's inequality and since $\haus(\Delta_\rho(x_0))$ is comparable to $a^{n-1}$, we get
\begin{equation}\label{f:balls}
c\,a^{n-1}\Lambda^2\le\int_{\Delta_\rho(X(y'))}|\nabla u|^2\,d\haus\le C\,a^{n-1}\Lambda^2\,,
\end{equation}
where the second inequality holds for every $y'\in S$, and the first one for every $y'\in\frac12S$.
Since $S$ contains a ball of radius $a$, it can be covered by at most $C|S|/a^{n-1}$ balls with centre in $S$ and radius $a/\sqrt{1+M^2}$. The corresponding sets $\Delta_a$ cover $X(S)$, and the upper bound in~\eqref{f:balls} gives
$\int_{X(S)}|\nabla u|^2\,d\haus\le C\,|S|\,\Lambda^2$.
On the other hand, $S_0\supset\e_nE\supset B'_{\e_na}$, so that the balls of radius $\frac{\e_na}4$ with centre in $b_S+\frac14S_0$ are contained in $\frac12S$. Among them, there are at least $c\,|S|/a^{n-1}$ which are disjoint; the corresponding sets $\Delta_{\e_na/4}$ are then disjoint and contained in $X(\frac12S)$, and the lower bound in~\eqref{f:balls} gives
$\int_{X(\frac12S)}|\nabla u|^2\,d\haus\ge c\,|S|\,\Lambda^2$.
\end{proof}

\subsection{Strict convexity and nondegeneracy}\label{ss:C1beta}

We now show that, assuming that $\fvm_V$ has a density bounded between two positive constants, the function $\phi$ which represents $\partial V$ in a chart solves a Monge--Amp\`ere equation, whose right-hand side
is doubling on sections by Proposition~\ref{t:doubling}. We recall that the Monge--Amp\`ere measure of $\phi$ is defined by $\mathcal M_\phi(E):=|\partial\phi(E)|$ for every Borel set $E$, where $\partial\phi(E)$ is the set of the subgradients of $\phi$ at the points of $E$,
and that $\phi$ solves the equation $\det D^2\phi=\eta$ in the sense of Aleksandrov if $\mathcal M_\phi$ is absolutely continuous with density $\eta$.

\begin{lemma}[The equation for the boundary graph]\label{l:MAgraph}
Let $\fvm_V=g\,\Hs$, with $0<c_0\le g\le C_0$, and let $\phi$ be as in~\eqref{f:chart}. Then $\phi$ solves, in the sense of Aleksandrov,
\begin{equation}\label{f:MA}
\det D^2\phi(y')=\big(1+|\nabla\phi(y')|^2\big)^{\frac{n+1}2}\,\frac{|\nabla u(X(y'))|^2}{g(\xi(y'))}\qquad\text{in }B'_{2r_1}\,,
\end{equation}
where $\xi(y')$ is the outer normal to $V$ at $X(y')$, which is unique for a.e.\ $y'$.
In particular, the Monge--Amp\`ere measure of $\phi$ satisfies $\mathcal M_\phi(S)\le C_d\,\mathcal M_\phi(\frac12S)$ for every section $S$ of $\phi$, with $C_d$ depending only on $n$, $R_0/r_0$ and $C_0/c_0$.
\end{lemma}

\begin{proof}
Equation~\eqref{f:MA} is obtained as in \cite[Proposition~7.5]{Je96}. The argument therein uses only that $\fvm_V$ is the image of $|\nabla u|^2\,d\haus$ under the Gauss map, and that $|\nabla u|>0$ $\haus$-a.e.\ on $\partial V$.
The latter property follows from the lower bound for $|\nabla u|$ in the proof of Lemma~\ref{l:63} and from Dahlberg's theorem \cite{Dahl}. Since $d\haus=(1+|\nabla\phi|^2)^{1/2}dy'$ on the graph of $\phi$, by~\eqref{f:MA} we have, for every Borel set $E\subset B'_{2r_1}$,
\[
\mathcal M_\phi(E)=\int_{X(E)}w\,|\nabla u|^2\,d\haus\,,\qquad w:=\frac{(1+|\nabla\phi|^2)^{\frac n2}}{g(\xi)}\,.
\]%
Since $C_0^{-1}\le w\le(1+M^2)^{n/2}c_0^{-1}$, the inequality $\mathcal M_\phi(S)\le C_d\,\mathcal M_\phi(\frac12S)$ follows by applying Proposition~\ref{t:doubling}.
\end{proof}

We are now in a position to prove the strict convexity of $\partial V$ (here and in the rest of this subsection, $V$ is as in Lemma~\ref{l:MAgraph}, and constants may depend also on $r_0$, $R_0$, $c_0$ and $C_0$). This is the point where the estimates of Subsections~\ref{ss:est} and~\ref{ss:doubling} are used: through Proposition~\ref{t:doubling}, they give the doubling property in Lemma~\ref{l:MAgraph},
which allows us to apply the extremal point theorem of Guti\'errez and Hartenstine \cite{GH03}.

\begin{proposition}[Strict convexity]\label{p:strict}
The boundary $\partial V$ is strictly convex. Moreover, for every $s>0$ there is $\mathfrak m(s)>0$, depending only on $n$, $r_0$, $R_0$, $c_0$, $C_0$ and $s$, such that
\begin{equation}\label{f:modulus}
\dist\Big(\frac{x+y}2,\partial V\Big)\ge\mathfrak m(s)\qquad\text{for every }x,y\in\partial V\text{ with }|x-y|\ge s\,.
\end{equation}
\end{proposition}

\begin{proof}
We argue as in \cite[Theorem~3$'$]{Je91}, where smooth domains are considered. Assume that $\partial V$ contains a nontrivial segment, let $\Pi_0$ be a supporting hyperplane containing it, and let $x_0$ be an extreme point of the face $\Pi_0\cap\overline V$.
Since $B_{r_0}(0)\subset V$, in the chart at $x_0$ the hyperplane $\Pi_0$ is the graph of an affine function $\ell_0$, with $\ell_0\le\phi$. The contact set $\{y'\in B'_{r_1}:\ \phi(y')=\ell_0(y')\}$ contains more than one point, and $0'$ is an extreme point of it.
Since the Monge--Amp\`ere measure of $\phi$ is doubling on sections by Lemma~\ref{l:MAgraph}, this contradicts the extremal point theorem \cite[Theorem~4.1]{GH03}.

If the second claim fails, there are $s>0$, domains $V_k$ which satisfy our assumptions with the same constants, and points $x_k,y_k\in\partial V_k$ such that $|x_k-y_k|\ge s$ and $\dist(\frac{x_k+y_k}2,\partial V_k)\to0$.
Up to a subsequence, $\overline{V_k}\to\overline V$ in the Hausdorff metric, $x_k\to x$ and $y_k\to y$. By Proposition~\ref{p:F}(iv), $V$ satisfies the same assumptions. Since $x$, $y$ and $\frac{x+y}2$ belong to $\partial V$, we have $[x,y]\subset\partial V$, a contradiction.
\end{proof}

\begin{proposition}[$C^{1,\beta}$ regularity and nondegeneracy]\label{t:C1beta}
The boundary $\partial V$ is of class $C^{1,\beta}$ for some $\beta\in(0,1)$, and $|\nabla u|\ge c_1>0$ on $\partial V$. Moreover, $\beta$, $c_1$ and the $C^{1,\beta}$ norm of $\partial V$ depend only on $n$, $c_0$, $C_0$, $r_0$ and $R_0$.
\end{proposition}

\begin{proof}
By Proposition~\ref{p:strict}, $\partial V$ is strictly convex, and by Lemma~\ref{l:MAgraph} it is locally the graph of a function $\phi$ whose Monge--Amp\`ere measure is doubling on sections. Hence $\partial V$ is of class $C^{1,\beta}$ by Caffarelli's regularity theorem \cite{Caf91},
where $\beta$ and the $C^{1,\beta}$ norm depend only on the doubling constant, on the modulus of strict convexity $\mathfrak m$ in~\eqref{f:modulus}, and on $n$, $r_0$, $R_0$ (see \cite[Theorem~4]{Je91}).

We now prove the lower bound for $|\nabla u|$, by a barrier argument as in Hopf's lemma.
By \cite[Corollary~8.36]{GT01} we have $u\in C^{1,\beta}(\overline V)$ and $|\nabla u|\le C\|u\|_\infty$. We first observe that, for every $\delta>0$, there is a constant $c>0$, depending also on $\delta$, such that $u\ge c$ at the points of $V$ whose distance from $\partial V$ is at least $\delta$.
For torsion, this follows by comparison with balls. For the eigenfunction, let $\bar x$ be a maximum point of $u$. Since $\int_Vu^2=1$, we have $u(\bar x)\ge|V|^{-1/2}$, and the gradient bound gives $\dist(\bar x,\partial V)\ge1/C$; hence the claim follows from Lemma~\ref{l:posit}(ii).

Now let $x_0\in\partial V$, and choose coordinates $y=(y',y_n)$ such that $x_0=0$ and $V\subset\{y_n>0\}$. Since $\partial V$ is of class $C^{1,\beta}$, there is a constant $L>0$ such that $y_n\le L|y'|^{1+\beta}$ on $\partial V$ near the origin. We compare $u$ with the function
\[
w(y):=y_n+A\,y_n^{1+\beta}-2L|y|^{1+\beta}\,.
\]
Since $\beta<1$ and $0<y_n\le|y|$ in $V$, we can fix $A$ so large that $w$ is subharmonic in $V$ and $w(0',y_n)\ge y_n$. If $r$ is small enough, we also have $w\le\frac32y_n-2L|y|^{1+\beta}$ in $V\cap B_r(0)$.
Hence $w\le0$ on $\partial V\cap B_r(0)$, and at the points of $V\cap\partial B_r(0)$ where $y_n\le \frac43Lr^{1+\beta}$. The remaining points of $V\cap\partial B_r(0)$ lie above the graph of $\partial V$, at height at least $\frac13Lr^{1+\beta}$, and hence they have distance from $\partial V$ bounded from below, so that $u\ge c$ there.
Since $u$ is superharmonic, the maximum principle gives $u\ge c\,w$ in $V\cap B_r(0)$. In particular $u(0',y_n)\ge c\,y_n$ for $y_n$ small, and hence $|\nabla u(x_0)|\ge c$.
\end{proof}

\begin{remark}\label{r:plane}
For $n=2$ the regularity of $\partial V$ can also be obtained by a direct argument. Indeed, let $S_V$ be the length measure of $\partial V$ pushed forward by the Gauss map. For every arc $I\subset\S^1$ we have $c_0\,|I|\le\fvm_V(I)\le\|\nabla u\|^2_{L^\infty(\partial V)}\,S_V(I)$.
The first inequality holds because $g\ge c_0$, and the second one because $\fvm_V$ is the image of $|\nabla u|^2\,d\mathcal H^1$ under the Gauss map, and $|\nabla u|$ is bounded on $\partial V$ by Proposition~\ref{p:F}(i).
Hence $\partial V$ has no corners, since a corner would give an arc $I$ with $S_V(I)=0$, and the angle of the outer normal is a Lipschitz function of the arc length, i.e.\ $\partial V$ is of class $C^{1,1}$.
\end{remark}

\subsection{Higher regularity}\label{ss:higher}

\begin{proposition}[Higher regularity]\label{t:reg}
Let $V$ be as in Lemma~\ref{l:MAgraph}, and assume $g\in C^{k,\gamma}(\sphere)$ for some $k\ge0$ and $\gamma\in(0,1)$.
Then $\partial V\in C^{k+2,\gamma}$, and its Gauss curvature is bounded between two positive constants.
\end{proposition}

\begin{proof}
We argue as in \cite[Section~7]{Je96}. Let $\nu_V$ be the Gauss map of $\partial V$. By Lemma~\ref{l:MAgraph}, the Gauss curvature of $\partial V$ equals $|\nabla u|^2/g(\nu_V)$ in the sense of Aleksandrov, and by Propositions~\ref{t:C1beta} and~\ref{p:F}(i) it is bounded between two positive constants.
Moreover, it is H\"older continuous, because so are $g$, $\nu_V$ and, by \cite[Corollary~8.36]{GT01}, $|\nabla u|$ on $\partial V$. Since $\partial V$ is strictly convex, by Caffarelli's regularity theorem \cite{Caf90b} (see \cite[Theorem~5]{Je91}) we have $\partial V\in C^{2,\gamma'}$ for some $\gamma'\in(0,1)$.

The conclusion follows by a standard bootstrap argument. Indeed, if $\partial V\in C^{i,\gamma'}$ for some $i\ge2$, then $u\in C^{i,\gamma'}(\overline V)$ by the Schauder estimates \cite[Theorem~6.19]{GT01}, so that $|\nabla u|$ and $\nu_V$ are of class $C^{i-1,\gamma'}$ on $\partial V$.
Hence, by \cite[Theorem~5]{Je91}, we gain one derivative at each step, until we reach the regularity allowed by $g$, namely $\partial V\in C^{k+2,\gamma}$.
\end{proof}

\begin{proof}[Proof of Theorem~\ref{t:B}]
By Proposition~\ref{p:F}(iii) we may translate $V$ so that $B_r(0)\subset V\subset B_{2R}(0)$, where $r$ and $R$ are the inradius and the circumradius of $V$, and apply Propositions~\ref{p:strict}, \ref{t:C1beta} and~\ref{t:reg}.
\end{proof}

\begin{proof}[Proof of Theorem~\ref{t:C} for torsion and eigenvalue]
 Let $K$ be an origin-symmetric solution, and $\delta\le h_K\le D$.
Then $\mu_K=g\,\Hs$ with $g:=\cF f/h_K$, so $\cF\min f/D\le g\le\cF\max f/\delta$ and $g$ is Lipschitz.
By  Proposition~\ref{t:reg} with $k=0$ and any $\gamma\in(0,1)$, $\partial K\in C^{2,\gamma}$, hence $h_K\in C^{2,\gamma}$ and $g\in C^{2,\gamma}$.
Iterating  Proposition~\ref{t:reg}, $\partial K\in C^\infty$.
\end{proof}

\begin{proof}[Proof of Theorem~\ref{t:C} for capacity]
Let $n\ge3$, and let $L$ be an origin-symmetric solution of~\eqref{f:weq} for capacity. Then $\fvm_L=g\,\Hs$, with $g:=\cF f/h_L$ positive and Lipschitz. By Jerison's regularity theorem \cite[Theorem~0.8]{Je96} (see also the comments following it for the case $n=3$), $\partial L\in C^{2,\gamma}$ for any $\gamma\in(0,1)$.
Hence $|\nabla u_L|$ is continuous up to $\partial L$, and it is bounded between two positive constants by Lemma~\ref{l:hopf}, so that the same holds for the Gauss curvature of $\partial L$, which equals $|\nabla u_L|^2/g(\nu_L)$, where $\nu_L$ is the Gauss map. Therefore $h_L$ and $g$ are of class $C^{2,\gamma}$, and by iteration $\partial L\in C^\infty$.
\end{proof}

\begin{remark}[Gradient bounds and long-time existence of smooth flows]\label{r:lowerbound}
Theorem~\ref{t:B} gives a positive lower bound for $|\nabla u|$ on the boundary of a convex body, provided the density of its first variation measure is bounded between two positive constants.
As mentioned in the Introduction, a positive lower bound for the gradient $|\nabla u_t|$ on $\partial\Omega_t$, uniform in time, is used in the proofs of long-time existence given in \cite{Hu24, HLM22, LZ24, SX22, ZZ24b, ZZ25, ZZ24, ZZ25b} for flows similar to~\eqref{f:flow}.
We describe here in more detail how this bound is obtained in these papers, and where, in our view, the gap lies. The bound is derived in different ways:
\begin{itemize}[leftmargin=1.2em]
\item[--] by comparison with the torsion function (or a similar barrier) of a ball contained in $\Omega_t$ and touching $\partial\Omega_t$, with radius independent of $t$ and of the contact point, in \cite[Remark~4.3]{Hu24}, \cite[Remark~3.1(iii)]{SX22}, \cite[Remark~4.3]{ZZ24}, \cite[proof of Lemma~4.4]{ZZ25}, and \cite[proof of Lemma~5.4]{ZZ25b}; this requires a uniform interior ball condition, which does not follow from the inclusions $B_r\subset\Omega_t\subset B_R$, and fails on convex polytopes;
\item[--] from the interior regularity of $u_t$ in \cite[proof of Lemma~5.5]{ZZ24b}; however, the same argument would apply also to convex polytopes, on which the bound fails;
\item[--] by the barrier argument of \cite[Lemma~3.1]{CNSXYZ} in \cite[Remark~4.3]{HLM22}; this requires a uniform $C^2$ control of $\Omega_t$, which is precisely the kind of regularity that has to be proved.
\end{itemize}
Finally, in \cite[proof of Lemma~3.8]{LZ24} the bound is used without a proof.

\smallskip
In the present paper such a bound is not needed, since we deal with discrete flows, which do not require any a priori regularity of the evolving bodies.
The continuous flows~\eqref{f:flow} are the subject of \cite{CF17}, where Theorem~\ref{t:B} is used as one of the main tools.
\end{remark}

\section*{Conflict of interest and data availability}
The authors declare that they have no conflict of interest.
No datasets were generated or analyzed during the current study.

\section*{Use of AI tools}
During the preparation of this work the authors used Claude (Anthropic) to assist with the editing of the text, the search and check of the literature, and the preliminary exploration of some proofs. The authors take full responsibility for the content of the publication.

\def\cprime{$'$}
\providecommand{\bysame}{\leavevmode\hbox to3em{\hrulefill}\thinspace}

\end{document}